%% file: main.tex
\documentclass[11pt,reqno]{amsart}
\input{header.tex}

\usepackage{lmodern,microtype,enumitem,fancyhdr,xcolor}
\definecolor{linkblue}{RGB}{20,50,90}
\hypersetup{colorlinks=true,linkcolor=linkblue,citecolor=linkblue,urlcolor=linkblue,
  pdftitle={A second Chern class splitting criterion for vector bundles on toric varieties},
  pdfauthor={Jingbo Yu},
  bookmarksnumbered=true}
\setlist{itemsep=2pt,topsep=5pt,parsep=0pt,leftmargin=*}
\setlist[enumerate]{label=(\roman*)}
\allowdisplaybreaks[1]
\numberwithin{equation}{section}
\date{}

\title{A second Chern class splitting criterion \\ for vector bundles on toric varieties}
\author{Jingbo Yu}

\address{% 
School of Mathematical Sciences, Key Laboratory of MEA (Ministry of Education) and Shanghai Key Laboratory of PMMP, East China Normal University, No.~500 Dongchuan Road, Shanghai 200241, P.~R.~China}

\email{52280155003@stu.ecnu.edu.cn}

\begin{document}

\subjclass[2020]{Primary 14J60; Secondary 14M25, 14C17}

\keywords{Toric varieties, vector bundles, uniform bundles,
splitting criteria, second Chern class}

\begin{abstract}
Let $X$ be a smooth projective toric variety over an algebraically closed field of arbitrary characteristic. Let $\mathcal{E}$ be a vector bundle that is uniform of type $(\mathcal{L}_1,\ldots,\mathcal{L}_r)$ with nef ordering and put $\mathcal{F}=\bigoplus_{i=1}^r \mathcal{L}_i$. We prove that $c_2(\mathcal{E}) \geq c_2(\mathcal{F})$ in $\mathrm{CH}^2(X)$ with equality if and only if $\mathcal{E}\cong\mathcal{F}$. This result extends to normal complete toric varieties. 
\end{abstract}

\maketitle

\input{Introduction}

\subsection*{AI Statement}
The author used AI to assist with developing and checking mathematical arguments, literature searches, and manuscript preparation. The author personally checked all mathematical arguments, consulted the cited sources, and takes full responsibility for the manuscript.

%\subsection*{Conflict of interest} The author declares no conflicts of interest.

%\subsection*{Data availability} Data sharing is not applicable to this article as no datasets were generated or analysed during the current study.

\input{Preliminary}

\input{Numerical_comparison}

\input{A_positivity_criterion_for_line_bundles}

\input{Proof_of_main_theorem}

\input{Example}

\subsection*{Acknowledgments}

The author is grateful to his supervisor, Professor Rong Du, for many helpful discussions and for his support throughout this project. This work was supported by the National Natural Science Foundation of China (Grant No.~12471040) and the Science and Technology
Commission of Shanghai Municipality (Grant No.~22DZ2229014).

\bibliographystyle{amsalpha}
\bibliography{bibliography}

\end{document}

%% file: header.tex
\usepackage{amsmath,amssymb,amsthm,mathrsfs,mathtools}
\usepackage[T1]{fontenc}
\usepackage{geometry}
\usepackage{hyperref}
\usepackage{tikz-cd}
\usepackage[all]{xy}
\usepackage{tikz}
\usetikzlibrary{arrows.meta,calc,decorations.pathmorphing}

\newtheorem{theorem}{Theorem}[section]
\newtheorem{lemma}[theorem]{Lemma}
\newtheorem{proposition}[theorem]{Proposition}
\newtheorem{corollary}[theorem]{Corollary}
\newtheorem*{claim}{Claim}

\theoremstyle{definition}
\newtheorem{definition}[theorem]{Definition}
\newtheorem{remark}[theorem]{Remark}
\newtheorem{example}[theorem]{Example}

%% file: Introduction.tex
\section{Introduction}

We work over an algebraically closed field $k$ of arbitrary characteristic. A basic problem in the theory of vector bundles is to determine when a bundle splits as a direct sum of line bundles. One approach is to study its restrictions to curves. By Grothendieck's splitting theorem, the restriction of a rank-$r$ vector bundle $\mathcal{E}$ on $\mathbb{P}^n$ to a line $\ell\subset\mathbb{P}^n$ has the form
\begin{align*}
    \mathcal{E}|_{\ell} \cong \bigoplus_{i=1}^{r}\mathcal{O}_{\mathbb{P}^1}(a_i), \qquad a_1\geq\cdots\geq a_r.
\end{align*}
The tuple $(a_1,\ldots,a_r)$ is its splitting type on $\ell$. By the semi-continuity theorem, the splitting type of a vector bundle is constant on general lines in $\mathbb{P}^n$. This splitting type is called the general splitting type of $\mathcal{E}$. The bundle is called uniform if its splitting type is independent of the choice of line $\ell$.

Uniformity is a strong condition in small rank. Sato proved that every uniform bundle of rank $r<n$ on $\mathbb{P}^n$ splits as a direct sum of line bundles \cite[Main Theorem~(1)]{Sat76}. The rank bound is sharp: for $n\geq2$, the tangent bundle $T_{\mathbb{P}^n}$ is uniform but does not split. Thus uniformity alone does not imply splitting in arbitrary rank.

Uniform bundles have also been studied on complex rational homogeneous varieties, using families of rational curves in place of lines on projective space. Splitting results under bounds on the rank were obtained by Mu\~noz, Occhetta, and Sol\'a Conde \cite{MOS12}, Pan \cite{Pan15}, and Du, Fang, and Gao \cite{DFG21}. Fang, Li, and Li obtained further splitting bounds on generalized Grassmannians \cite{FLL25}.

Without uniformity, one can also use the second Chern class to detect splitting. Let $\mathcal{E}$ be a vector bundle on $\mathbb{P}^n$, where $n\geq2$, and let $(a_1,\ldots,a_r)$ be the general splitting type of $\mathcal{E}$. Put $\mathcal{F} = \bigoplus_{i=1}^{r}\mathcal{O}_{\mathbb{P}^n}(a_i)$. Then Elencwajg and Forster \cite[Corollary~2.12]{EF80} proved that $c_2(\mathcal{E})\geq c_2(\mathcal{F})$ in $\mathrm{CH}^2(\mathbb{P}^n)\cong\mathbb{Z}$ and equality holds if and only if $\mathcal{E}\cong\mathcal{F}$. In characteristic zero, Bertone and Roggero~\cite[Theorem~3]{BR10} refined the lower bound of $c_2(\mathcal{E})$ for a torsion free sheaf $\mathcal{E}$ on $\mathbb{P}^n$ using a global section type. For reflexive sheaves, $c_2(\mathcal{E})=c_2(\mathcal{F})$ if and only if $\mathcal{E}\cong\mathcal{F}$~\cite[Corollary~5 and Theorem~3]{BR10}.

Inspired by the above results, we wish to give a second Chern class splitting criterion for vector bundles with certain uniformity on toric varieties. The testing curves we use are the irreducible torus-invariant curves, each of which is isomorphic to $\mathbb{P}^1$ on a complete toric variety. We prescribe the restrictions of $\mathcal{E}$ to these curves by line bundles $\mathcal{L}_1,\ldots,\mathcal{L}_r$ on $X$. We also require an ordering of the $\mathcal{L}_i$ that is compatible with their degrees on every curve. 

\begin{definition}
For line bundles $\mathcal{L}_1,\ldots,\mathcal{L}_r$ on a variety $X$, we say $\mathcal{L}_1,\ldots,\mathcal{L}_r$ are in nef ordering if $\mathcal{L}_i \otimes \mathcal{L}_{i+1}^{-1}$ is nef for $i=1,\ldots,r-1$. 
\end{definition}

On projective space, any collection of line bundles can be put in nef ordering by arranging their degrees in decreasing order. On a general toric variety, a collection of line bundles need not admit a nef ordering. For example, take $X=\mathbb{P}^1 \times \mathbb{P}^1$ and set
\begin{align*}
    \mathcal{L}_1=\mathcal{O}_X(1,0), \quad \mathcal{L}_2=\mathcal{O}_X(0,1).
\end{align*}
Then neither $\mathcal{L}_1 \otimes \mathcal{L}_2^{-1}$ nor $\mathcal{L}_2 \otimes \mathcal{L}_1^{-1}$ is nef. The key point is that the nef ordering gives nonincreasing degrees on every integral curve.

Nef ordering on toric varieties already appeared in \cite[Theorem~1.5]{BS24}, where Brown and Sayrafi proved a Horrocks-type splitting criterion.

\begin{theorem}[{\cite[Theorem~1.5]{BS24}}]
Let $X$ be a smooth projective toric variety with $\rho(X)=2$ and $\mathcal{E}$ a vector bundle. Let $\mathcal{L}_1,\ldots,\mathcal{L}_r$ be line bundles on $X$ with nef ordering. Put $\mathcal{F}=\bigoplus_{i=1}^r \mathcal{L}_i$. Then $\mathcal{E} \cong \mathcal{F}$ if and only if $H^q(X,\mathcal{E}\otimes \mathcal{L}) \cong H^q(X,\mathcal{F}\otimes \mathcal{L})$ for all $q\geq0$ and all $\mathcal{L} \in \operatorname{Pic}X$.
\end{theorem}

The following result of Sayrafi treats arbitrary smooth projective toric varieties under the stronger assumption of some ample ordering.

\begin{theorem}[{\cite[Theorem~1]{Say24}}]
Let $X$ be a smooth projective toric variety and $\mathcal{E}$ a vector bundle. Let $\mathcal{L}_1,\ldots,\mathcal{L}_r$ be line bundles on $X$ such that $\mathcal{L}_i \otimes \mathcal{L}_{i+1}^{-1}$ is ample for $i=1,\ldots,r-1$. Put $\mathcal{F}=\bigoplus_{i=1}^r \mathcal{L}_i^{\oplus m_i}$ with $m_i\geq1$. Then $\mathcal{E} \cong \mathcal{F}$ if and only if $H^q(X,\mathcal{E}\otimes \mathcal{L}) \cong H^q(X,\mathcal{F}\otimes \mathcal{L})$ for all $q\geq0$ and all $\mathcal{L} \in \operatorname{Pic}X$.
\end{theorem}

Now we can formulate the uniformity we need.

\begin{definition}\label{def:uniformity-toric}
Let $X$ be a complete toric variety and $\mathcal{E}$ a vector bundle of rank $r$. For line bundles $\mathcal{L}_1,\ldots,\mathcal{L}_r$ on $X$, we say that $\mathcal{E}$ is uniform of type $(\mathcal{L}_1,\ldots,\mathcal{L}_r)$ if
\begin{align*}
    \mathcal{E}|_C \cong \bigoplus_{i=1}^r \mathcal{L}_i|_C \text{ as ordinary vector bundles,}
\end{align*}
for every (irreducible) invariant curve $C$ on $X$. If in addition $\mathcal{L}_1,\ldots,\mathcal{L}_r$ are in nef ordering, then we say $\mathcal{E}$ is uniform of type $(\mathcal{L}_1,\ldots,\mathcal{L}_r)$ with nef ordering, and we call $\mathcal{F}=\bigoplus_{i=1}^r\mathcal{L}_i$ the splitting model of $\mathcal{E}$. 
\end{definition}

See Corollary~\ref{cor:2-2} for basic properties of this definition. Our notion of uniformity on a toric variety requires testing only finitely many invariant curves, while uniformity on projective spaces or rational homogeneous varieties requires testing on families of rational curves. A related notion of splitting type for torus equivariant bundles was introduced by Liu and Yau \cite[Definition~3.1]{LY00}, with additional nontriviality and sign conditions on the line bundles.

It should be remarked that even if $\mathcal{E}$ is uniform with nef ordering and $\mathcal{E}$ is split, $\mathcal{E}$ need not be isomorphic to its splitting model. For example, on $X=\mathbb{P}^1\times\mathbb{P}^1$, put
\begin{align*}
    \mathcal{E}=\mathcal{O}_X(1,0)\oplus\mathcal{O}_X(0,1), \qquad \mathcal{F} = \mathcal{O}_X(1,1)\oplus\mathcal{O}_X.
\end{align*}
Then $\mathcal{E}$ is uniform of type $(\mathcal{O}_X(1,1),\mathcal{O}_X)$ with nef ordering and split, but $\mathcal{E}$ is not isomorphic to its splitting model $\mathcal{F}$. Although the splitting model agrees with $\mathcal{E}$ on every invariant curve, this agreement need not extend to an isomorphism on $X$. We therefore ask what further information distinguishes $\mathcal{E}$ from its splitting model. 

Our main theorem answers this question using the second Chern class. We write $\mathrm{CH}^2(X)$ for the Chow group of codimension-two cycles modulo rational equivalence. For a class $\alpha\in\mathrm{CH}^2(X)$, the notation $\alpha\geq0$ means that $\alpha$ can be represented by an effective cycle.

\begin{theorem}\label{thm:main-theorem}
Let $X$ be a smooth projective toric variety over an algebraically closed field of arbitrary characteristic. Let $\mathcal{E}$ be a vector bundle that is uniform of type $(\mathcal{L}_1,\ldots,\mathcal{L}_r)$ with nef ordering and put $\mathcal{F}=\bigoplus_{i=1}^r\mathcal{L}_i$. Then 
\begin{enumerate}
    \item[$(1)$] $c_2(\mathcal{E}) \geq c_2(\mathcal{F})$ in $\mathrm{CH}^2(X)$.
    \item[$(2)$] $\mathcal{E}\cong\mathcal{F}$ if and only if $c_2(\mathcal{E})=c_2(\mathcal{F})$ in $\mathrm{CH}^2(X)$. 
\end{enumerate}
\end{theorem}

We can also extend Theorem~\ref{thm:main-theorem} to normal complete toric varieties, with the second Chern class equality interpreted in operational Chow cohomology $A^2(X)$, see Corollary~\ref{thm:main-theorem-normal-complete}.

\begin{corollary}
Let $X$ be a smooth projective toric variety of dimension $n\geq2$ over an algebraically closed field of arbitrary characteristic. Let $\mathcal{E}$ be a vector bundle that is uniform of type $(\mathcal{L}_1,\ldots,\mathcal{L}_r)$ with nef ordering and put $\mathcal{F}=\bigoplus_{i=1}^r\mathcal{L}_i$. Then $\mathcal{E} \cong \mathcal{F}$ if and only if
\begin{align*}
    (c_2(\mathcal{E})-c_2(\mathcal{F}))H^{n-2}=0 \quad \text{for some ample divisor } H.
\end{align*}
\end{corollary}

\begin{proof}
It suffices to prove the if part. By Theorem~\ref{thm:main-theorem}~(1), the class $c_2(\mathcal E)-c_2(\mathcal F)$ is represented by an effective cycle $Z$. Since every nonzero effective cycle of codimension two has positive degree with respect to $H$, the equality $Z H^{n-2}=0$ implies $Z=0$, hence $c_2(\mathcal{E})=c_2(\mathcal{F})$. Theorem~\ref{thm:main-theorem}~(2) then gives $\mathcal E\cong\mathcal F$.
\end{proof}

Proof strategy of Theorem~\ref{thm:main-theorem}: Assume $n=\dim X\geq2$ and fix an ample divisor $H$ on $X$. We first derive a Chern-character identity from the $H$-slope Harder-Narasimhan filtration of $\mathcal{E}$:
\begin{align*}
    2(c_2(\mathcal{E}) - c_2(\mathcal{F}))H^{n-2} = \sum_{j=1}^m \frac{1}{q_j} \Delta(\mathcal{Q}_j)H^{n-2} + \sum_{i=1}^r (a_i^2-b_i^2)H^{n-2}.
\end{align*}
The two sums on the right are nonnegative: the first by the Bogomolov inequality, and the second by the numerical comparison in Section 3. To apply the numerical comparison, we need positivity properties of the determinant line bundles arising from the H-N filtration. These follow from the criterion in Section 4, whose proof uses degenerations of curves under the torus action. Applying the resulting inequality to invariant surfaces shows that $c_2(\mathcal{E})-c_2(\mathcal{F})$ is nef, which implies $c_2(\mathcal{E})-c_2(\mathcal{F})\geq0$ for a smooth complete toric variety. If $c_2(\mathcal{E})=c_2(\mathcal{F})$, equality holds in both estimates. The Bogomolov equality case, together with a depth argument, shows that each H-N quotient is a direct sum of copies of a line bundle. The numerical equality case gives a nef ordering of these line bundles. Demazure vanishing then splits the H-N filtration, and uniqueness of the splitting model identifies the summands with the prescribed $\mathcal{L}_i$.

Section~2 collects the definitions and preliminary results. Section~3 proves the numerical comparison and its equality case. Section~4 proves the positivity criterion for line bundles, which is needed for applying the numerical comparison in Section~5. Section~5 proves Theorem~\ref{thm:main-theorem}. Section~6 gives concluding remarks and examples.

%% file: Preliminary.tex
\section{Preliminaries}

Throughout this paper, we work over an algebraically closed field $k$ of arbitrary characteristic. A variety is an integral separated scheme of finite type over $k$. A point is a closed point unless specified. A variety of dimension one or two is called a curve or a surface. A vector bundle is a locally free coherent sheaf.

\subsection{Toric varieties and line bundles}

A toric variety $X$ is a normal variety with a Zariski dense torus $T$ whose action on itself extends to all of $X$. Our reference for toric varieties is \cite{CLS11}, which works over the complex numbers. The results from \cite{CLS11} used below hold over any algebraically closed field. An invariant curve on $X$ is a curve that is invariant under the $T$-action. If $X$ is a complete toric variety, then every invariant curve on $X$ is isomorphic to  $\mathbb{P}^1$ \cite[Section~3.2]{CLS11}. Every line bundle $\mathcal{L}$ on a toric variety admits a torus linearization \cite[Section~4.2]{CLS11}. In particular, we have $t^*\mathcal{L}\cong\mathcal{L}$ for every $t\in T$.

\begin{proposition}[{\cite[Proposition~6.3.15]{CLS11}}]\label{prop:2-1}
Let $X$ be a complete toric variety and $\mathcal{L}$ a line bundle on $X$. Then $\mathcal{L}\cong\mathcal{O}_X$ if and only if $\mathcal{L}|_C\cong\mathcal{O}_C$ for every invariant curve $C$ on $X$.
\end{proposition}

\begin{corollary}\label{cor:2-2}
Let $X$ be a complete toric variety and $\mathcal{E}$ a vector bundle.
\begin{enumerate}
    \item[$(1)$] If $\mathcal{E}$ is uniform of type $(\mathcal{L}_1,\cdots,\mathcal{L}_r)$, then $\det \mathcal{E}\cong\bigotimes_{i=1}^r\mathcal{L}_i$, hence $c_1(\mathcal{E})=\sum_{i=1}^rc_1(\mathcal{L}_i)$.
    \item[$(2)$]  If $\mathcal{E}$ admits a uniform type $(\mathcal{L}_1,\cdots,\mathcal{L}_r)$ with nef ordering, then this type is unique. More precisely, if $\mathcal{E}$ is uniform of types $(\mathcal{L}_1,\ldots,\mathcal{L}_r)$ and $(\mathcal{L}_1',\ldots,\mathcal{L}_r')$, both with nef ordering, then $\mathcal{L}_i\cong\mathcal{L}_i'$ for every $i$.
\end{enumerate}
\end{corollary}

\begin{proof}
(1) $\det \mathcal{E} \otimes \mathcal{L}_1^{-1} \otimes \cdots \otimes \mathcal{L}_r^{-1}|_C \cong \mathcal{O}_C$ is trivial for every invariant curve $C$ on $X$, hence $\det \mathcal{E} \otimes \mathcal{L}_1^{-1} \otimes \cdots \otimes \mathcal{L}_r^{-1}$ is trivial by Proposition~\ref{prop:2-1}.

(2) For an invariant curve $C \cong \mathbb{P}^1$ on $X$, write $\mathcal{L}_i|_C \cong \mathcal{O}_C(a_i^C)$ and $\mathcal{L}_i'|_C \cong \mathcal{O}_C(b_i^C)$. Then
\begin{align*}
    a_1^C \geq \ldots \geq a_r^C, \qquad b_1^C \geq \ldots \geq b_r^C
\end{align*}
because $\mathcal{L}_i \otimes \mathcal{L}_{i+1}^{-1}$ and $\mathcal{L}_i' \otimes \mathcal{L}_{i+1}'^{-1}$ are nef. Since $\bigoplus_i \mathcal{L}_i |_C \cong \mathcal{E}|_C \cong \bigoplus_i \mathcal{L}_i' |_C$, we have $a_i^C=b_i^C$ for every $i$ by uniqueness of the ordered splitting degrees on $C\cong\mathbb P^1$. Therefore
\begin{align*}
    \mathcal{L}_i \otimes \mathcal{L}_i'^{-1} |_C \cong \mathcal{O}_C(a_i^C-b_i^C) = \mathcal{O}_C
\end{align*}
is trivial for every $i$ and every invariant curve $C$. Proposition~\ref{prop:2-1} gives the result.
\end{proof}

The proof of Corollary~\ref{cor:2-2} (2) highlights the role of nef ordering: the nef ordering of $\mathcal{L}_1,\ldots,\mathcal{L}_r$ gives nonincreasing degrees on every invariant curve.

\subsection{Semistability and Bogomolov inequality}

Let $X$ be a smooth projective variety of dimension $n$ and $H$ an ample divisor. For a torsion free sheaf $\mathcal{F}$ of positive rank, its $H$-slope is
\begin{align*}
    \mu_H(\mathcal{F})=\frac{c_1(\mathcal{F})H^{n-1}}{\operatorname{rk}\mathcal{F}}.
\end{align*}
The sheaf $\mathcal{F}$ is $H$-semistable if $\mu_H(\mathcal{G})\leq\mu_H(\mathcal{F})$ for every coherent subsheaf $\mathcal{G} \subset \mathcal{F}$ with $0 < \operatorname{rk} \mathcal{G} < \operatorname{rk} \mathcal{F}$. In characteristic zero, we say $\mathcal{F}$ is strongly $H$-semistable if it is $H$-semistable. In positive characteristic, we say $\mathcal{F}$ is strongly $H$-semistable if $\mathcal{F}$ and all its iterated Frobenius pullbacks are $H$-semistable.

\begin{lemma}\label{lem:2-stongly-ss}
Let $X$ be a smooth projective toric variety and $H$ an ample divisor. Then every $H$-semistable sheaf is strongly $H$-semistable.
\end{lemma}

\begin{proof}
Assume $\operatorname{char}k>0$. Let $D=X\setminus T$ be the reduced toric boundary. The toric logarithmic cotangent sequence gives $\Omega_X^1 \subset \Omega_X^1(\log D) \cong \mathcal{O}_X^{\oplus n}$, see \cite[Theorem~8.1.1]{CLS11}. Therefore
\begin{align*}
    \mu_{H,\max}(\Omega_X^1) = \max \{ \mu_H(\mathcal{F}) \mid \mathcal{F} \subset \Omega_X^1\} \leq 0,
\end{align*}
because $\mathcal{O}_X^{\oplus n}$ is $H$-semistable and $\mu_H(\mathcal{O}_X^{\oplus n})=0$. By \cite[Corollary~3.13]{Sun2010}, $\mu_{H,\max}(\Omega_X^1)\leq0$ implies that every $H$-semistable sheaf on $X$ is strongly $H$-semistable.
\end{proof}

\begin{lemma}\label{lem:2-src}
Let $X$ be a smooth projective toric variety and $\mathcal{Q}$ a vector bundle of rank $q$. If for every morphism $\gamma:\mathbb{P}^1\rightarrow X$, the pullback $\gamma^*\mathcal{Q}$ is semistable, then $\mathcal{Q}\cong\mathcal{M}^{\oplus q}$ for some line bundle $\mathcal{M}$ on $X$.
\end{lemma}

\begin{proof}
The lemma is true for smooth projective separably rationally connected varieties by \cite[Theorem~1.2]{BdS13}. Since $X$ is a smooth projective toric variety, it is rational, hence it is separably rationally connected \cite[Proposition~IV.3.3.1]{Kol96}. 
\end{proof}

Recall that for a torsion free sheaf $\mathcal{Q}$ of rank $q>0$, its discriminant is defined by
\begin{align*}
    \Delta(\mathcal{Q})=2q\,c_2(\mathcal{Q})-(q-1)c_1(\mathcal{Q})^2 \in\mathrm{CH}^2(X).
\end{align*}

\begin{proposition}[Bogomolov inequality]\label{prop:toric-bogomolov}
Let $X$ be a smooth projective toric variety of dimension $n\geq2$ and $H$ an ample divisor. If $\mathcal{Q}$ is an $H$-semistable torsion free sheaf, then we have $\Delta(\mathcal{Q})H^{n-2}\geq0$. If $\mathcal{Q}$ is an $H$-semistable reflexive sheaf, then $\Delta(\mathcal{Q})H^{n-2}=0$ if and only if there is a line bundle $\mathcal{M}$ on $X$ such that $\mathcal{Q} \cong \mathcal{M}^{\oplus q}$.
\end{proposition}

\begin{proof}
By Lemma~\ref{lem:2-stongly-ss}, $\mathcal{Q}$ is strongly $H$-semistable. The inequality follows from \cite[Corollary~3.12, Theorem~3.13]{Lan22}, with the correction to the proof described in~\cite{Lan23err}.

Suppose that $\mathcal{Q}$ is an $H$-semistable reflexive sheaf. If $\mathcal{Q}\cong\mathcal{M}^{\oplus q}$, then $\Delta(\mathcal{Q})=0$. Conversely, if $\Delta(\mathcal{Q})H^{n-2}=0$, then $\mathcal{Q}$ is a vector bundle and universally semistable by \cite[Theorem~1.1]{FL22}. In particular, $\gamma^*\mathcal{Q}$ is semistable for every morphism $\gamma:\mathbb{P}^1 \rightarrow X$. By Lemma~\ref{lem:2-src}, we have $\mathcal{Q}\cong\mathcal{M}^{\oplus q}$ for some line bundle $\mathcal{M}$ on $X$.
\end{proof}

\subsection{Harder-Narasimhan filtration}

Let $X$ be a smooth projective variety and $H$ an ample divisor. Let $\mathcal{E}$ be a vector bundle of rank $r$ on $X$. The $H$-slope Harder-Narasimhan filtration of $\mathcal{E}$ is the unique filtration:
\begin{align*}
    0 = \mathcal{E}_0 \subset \mathcal{E}_1 \subset \cdots \subset \mathcal{E}_m=\mathcal{E}, \qquad \mathcal{Q}_j=\mathcal{E}_j/\mathcal{E}_{j-1},
\end{align*}
satisfying:
\begin{enumerate}
    \item Every $\mathcal{E}_j$ is a saturated subsheaf of $\mathcal{E}$. (In fact, $\mathcal{E}_j$ is reflexive because it is a saturated subsheaf of the locally free, and hence reflexive sheaf $\mathcal{E}$.)
    \item Every $\mathcal{Q}_j$ is torsion free and $H$-semistable.
    \item The slopes of the quotients strictly decrease: $\mu_H(\mathcal{Q}_1)>\cdots>\mu_H(\mathcal{Q}_m)$.
\end{enumerate}
Such a filtration exists by \cite[Theorem~1.6.7 and Definition~1.6.9]{HL10}. We use the following notation.
\begin{itemize}
    \item $q_j = \operatorname{rk}\mathcal{Q}_j$ for $j=1,\ldots,m$.
    \item $s_j = \operatorname{rk} \mathcal{E}_j = q_1+\cdots+q_j$ for $j=1,\ldots,m$ and set $s_0=0$.
    \item Define $b_1,\ldots,b_r$ by
        \begin{align*}
            b_{s_{j-1}+1}=\cdots=b_{s_j} = \frac{c_1(\mathcal{Q}_j)}{q_j}, \qquad 1\leq j\leq m.
        \end{align*}
\end{itemize}

Recall the second Chern character of a torsion free sheaf $\mathcal{Q}$ of rank $q$ is given by
\begin{align*}
    \operatorname{ch}_2(\mathcal{Q})=\frac{c_1(\mathcal{Q})^2-2c_2(\mathcal{Q})}{2} \in\mathrm{CH}^2(X)_{\mathbb{Q}}.
\end{align*}
The definitions give
\begin{equation}
    2\operatorname{ch}_2(\mathcal{Q}) = \frac{c_1(\mathcal{Q})^2}{q} - \frac{\Delta(\mathcal{Q})}{q}. \label{eq:ch_2-Delta-formula}
\end{equation}

\begin{lemma}\label{lem:motivation-formula}
Let $X$ be a smooth projective toric variety of dimension $n\geq2$ and $H$ an ample divisor. Let $\mathcal{E}$ be a vector bundle that is uniform of type $(\mathcal{L}_1,\ldots,\mathcal{L}_r)$. Put $\mathcal{F}=\bigoplus_{i=1}^r\mathcal{L}_i$ and $a_i=c_1(\mathcal{L}_i)$. Then
\begin{align*}
    2(c_2(\mathcal{E}) - c_2(\mathcal{F}))H^{n-2} = \sum_{j=1}^m \frac{1}{q_j} \Delta(\mathcal{Q}_j)H^{n-2} + \sum_{i=1}^r (a_i^2-b_i^2)H^{n-2},
\end{align*}
where $\mathcal{Q}_j$, $q_j$, and $b_i$ are defined above using
the $H$-slope H-N filtration of $\mathcal{E}$.
\end{lemma}

\begin{proof}
Since $b_i=\frac{c_1(\mathcal{Q}_j)}{q_j}$ is constant for $s_{j-1}+1 \leq i \leq s_j$, we have
\begin{align*}
    \sum_{i=1}^r b_i^2 = \sum_{j=1}^m q_j \left(\frac{c_1(\mathcal{Q}_j)}{q_j}\right)^2 = \sum_{j=1}^m \frac{c_1(\mathcal{Q}_j)^2}{q_j}.
\end{align*}
From the additivity of $\operatorname{ch}_2$ and (\ref{eq:ch_2-Delta-formula}), we have
\begin{align*}
    2\operatorname{ch}_2(\mathcal{E}) = \sum_{j=1}^m 2\operatorname{ch}_2(\mathcal{Q}_j) = \sum_{j=1}^m  \left( \frac{c_1(\mathcal{Q}_j)^2}{q_j} - \frac{\Delta(\mathcal{Q}_j)}{q_j} \right) = \sum_{i=1}^r b_i^2 - \sum_{j=1}^m \frac{\Delta(\mathcal{Q}_j)}{q_j}. 
\end{align*}
Meanwhile we can directly express $\operatorname{ch}_2(\mathcal{F})$ in terms of the $a_i$: 
\begin{align*}
    2\operatorname{ch}_2(\mathcal{F}) = c_1(\mathcal{F})^2 - 2c_2(\mathcal{F}) = \left(\sum_{i=1}^r a_i\right)^2 - 2\sum_{1 \leq i<j \leq r} a_i a_j = \sum_{i=1}^r a_i^2.
\end{align*}
Subtracting the formulas for $2\operatorname{ch}_2(\mathcal{E})$ and $2\operatorname{ch}_2(\mathcal{F})$ gives:
\begin{align*}
    2c_2(\mathcal{E}) - 2c_2(\mathcal{F}) = c_1(\mathcal{E})^2 - c_1(\mathcal{F})^2 + \sum_{j=1}^m \frac{1}{q_j} \Delta(\mathcal{Q}_j) + \sum_{i=1}^r (a_i^2-b_i^2).
\end{align*}  
Since $c_1(\mathcal{E})=c_1(\mathcal{F})$ by Corollary~\ref{cor:2-2}, intersecting with $H^{n-2}$ gives the result.
\end{proof}

%% file: Numerical_comparison.tex
\section{A numerical comparison}

By Proposition~\ref{prop:toric-bogomolov}, the first sum in Lemma~\ref{lem:motivation-formula} is nonnegative. In this section, we give sufficient conditions for the second sum to be nonnegative and describe the equality case.

Let $X$ be a smooth projective variety of dimension $n\geq2$ and $H$ an ample divisor. Let $h=\frac{1}{\sqrt[n]{H^n}} H \in N^1(X)_{\mathbb{R}}$, so that $h^n=1$. Write
\begin{align*}
    B(D,D')=DD'h^{n-2}, \quad D,D' \in N^1(X)_{\mathbb R}.
\end{align*}
Write $H^{\perp} = \{ D \mid B(D,h)=0 \}$. Then every class has a unique decomposition:
\begin{align*}
    D=th+v, \quad \text{where } t=B(D,h) \text{ and } v \in H^{\perp}.
\end{align*}
The Hodge index theorem in the form of
\cite[Theorem~6.4]{GRT16}, which applies with a real ample class in arbitrary characteristic, says that $B$ has signature $(1,\rho-1)$, where $\rho=\dim N^1(X)_{\mathbb R}$. Since $B$ is negative definite on $H^{\perp}$, we can equip $H^\perp$ with the inner product $v \cdot v'=-B(v,v')$ for $v,v' \in H^{\perp}$, and write $\lVert v\rVert = \sqrt{v \cdot v} = \sqrt{-B(v,v)}$. Then
\begin{align*}
    B(D,D') = B(th+v,t'h+v') = tt' - v \cdot v'.
\end{align*}
We define the closed positive cone $\mathcal{P}_H$ of $H$ to be
\begin{align*}
    \mathcal{P}_H =\{D \mid B(D,D)\geq0,\ B(D,h)\geq0\} =\{D=th+v \mid t\geq\lVert v\rVert \} \subset N^1(X)_{\mathbb{R}}.
\end{align*}
It is a convex cone containing the nef cone.

We prove the following numerical comparison in this section.

\begin{proposition}\label{prop:numerical-comparison}
Let $X$ be a smooth projective variety of dimension $n \geq 2$ and $H$ an ample divisor. Suppose $a_1,\ldots,a_r,b_1,\ldots,b_r\in N^1(X)_{\mathbb R}$ satisfy:
\begin{enumerate}
  \item[(i)] $N_i=a_i-a_{i+1}$ is nef for $1\leq i<r$;
  \item[(ii)] $(b_i-b_{i+1})H^{n-1}\geq 0$ for $1\leq i<r$;
  \item[(iii)] $R_i=\sum_{j=1}^{i}(a_j-b_j)$ belongs to
  $\mathcal P_H$ for $1\leq i<r$, and $R_r=0$.
\end{enumerate}
Then we have
\begin{align*}
    \sum_{i=1}^{r}(a_i^2-b_i^2)H^{n-2}\geq 0.
\end{align*}
If equality holds, then $b_i-b_{i+1}$ is nef for $1\leq i<r$.
\end{proposition}

Retain the hypotheses of Proposition~\ref{prop:numerical-comparison} for the rest of this section. We also put $R_0=0$. Notice that we may replace $H$ by the normalized $h$ in the inequality. Put 
\begin{align*}
    Q=\sum_{i=1}^{r} \left(B(a_i,a_i)-B(b_i,b_i)\right) = \sum_{i=1}^{r}(a_i^2-b_i^2)h^{n-2}.
\end{align*}
We will prove $Q\geq0$ in Lemma~\ref{lem:4-3}, and prove that $Q=0$ implies nefness of $b_i-b_{i+1}$ in Lemma~\ref{lem:4-5}.

We express $Q$ in terms of $N_i$ and $R_i$. Since $a_i-b_i=R_i-R_{i-1}$ and $R_0=R_r=0$, we have
\begin{align*}
    Q &= \sum_{i=1}^r B(a_i-b_i,a_i+b_i) \\
    &= \sum_{i=1}^r B(R_i-R_{i-1},a_i+b_i) \\
    &= \sum_{i=1}^{r-1} B(R_i,a_i+b_i) - \sum_{i=1}^{r-1} B(R_i,a_{i+1}+b_{i+1}) \\
    &= \sum_{i=1}^{r-1} B(R_i,N_i+b_i-b_{i+1}).
\end{align*}
Since $b_i-b_{i+1}=N_i-2R_i+R_{i-1}+R_{i+1}$, we have
\begin{equation}\label{eq:4-expression-of-Q}
    Q = 2\sum_{i=1}^{r-1}B(R_i,N_i) - 2\sum_{i=1}^{r-1}B(R_i,R_i) + 2\sum_{i=1}^{r-2}B(R_i,R_{i+1}).
\end{equation}

More detailed analysis of the expression of $Q$ is needed. Write $N_i=x_i h+v_i$ and $R_i=y_i h+w_i$. Substituting in (\ref{eq:4-expression-of-Q}), we have
\begin{equation}\label{eq:4-expression-of-Q/2}
    \frac{Q}{2} = \sum_{i=1}^{r-1} (x_i y_i - v_i \cdot w_i) - \sum_{i=1}^{r-1} (y_i^2 - w_i \cdot w_i) + \sum_{i=1}^{r-2} (y_i y_{i+1} - w_i \cdot w_{i+1}).
\end{equation}
Put $z_i=\|w_i\|$ and $\delta_i=y_i-z_i$. Since $R_0=R_r=0$, we have $y_0=y_r=z_0=z_r=\delta_0=\delta_r=0$. By (i) and (iii), $N_i$ and $R_i$ lie in $\mathcal{P}_H$, therefore 
\begin{equation}\label{eq:4-x_i>=|v_i|---delta_i>=0}
    x_i\geq\|v_i\|, \quad \delta_i = y_i-z_i\geq 0
\end{equation}
By (ii) and the relation $b_i-b_{i+1}=N_i-2R_i+R_{i-1}+R_{i+1}$, we have
\begin{equation}\label{eq:4-g_i>=0}
    g_i:=x_i-2y_i+y_{i-1}+y_{i+1} = B(b_i-b_{i+1},h)\geq 0.
\end{equation}
In order to prove $Q/2\geq0$, we rewrite (\ref{eq:4-expression-of-Q/2}) according to (\ref{eq:4-g_i>=0}) to get:
\begin{align*}
    \frac{Q}{2} &= \sum_{i=1}^{r-1} (x_i-2y_i+y_{i-1}+y_{i+1})(y_i-z_i) + \sum_{i=1}^{r-1} (y_i-y_{i-1})y_i \\
    & \quad + \sum_{i=1}^{r-1} (x_i-2y_i+y_{i-1}+y_{i+1})z_i - \sum_{i=1}^{r-1} v_i \cdot w_i + \sum_{i=1}^{r-1}z_i^2 - \sum_{i=1}^{r-2} w_i \cdot w_{i+1}. 
\end{align*}
We want to apply the Cauchy-Schwarz inequality, so we write
\begin{align*}
    \frac{Q}{2} &= \sum_{i=1}^{r-1} g_i \delta_i + \sum_{i=1}^{r-1}(x_i z_i-v_i\cdot w_i) +\sum_{i=1}^{r-2}(z_i z_{i+1}-w_i\cdot w_{i+1}) \\
    & \quad + \sum_{i=1}^{r-1} (y_i-y_{i-1})y_i + \sum_{i=1}^{r-1} (-2y_i+y_{i-1}+y_{i+1})z_i + \sum_{i=1}^{r-1}z_i^2 - \sum_{i=1}^{r-1}z_i z_{i+1}.
\end{align*}
Remember that $\delta_i=y_i-z_i$, so we have the final expression of $Q$:
\begin{equation}\label{eq:4-finial-expression-of-Q/2}
    \frac{Q}{2} = \sum_{i=1}^{r-1} g_i \delta_i + \sum_{i=1}^{r-1}(x_i z_i-v_i\cdot w_i) +\sum_{i=1}^{r-2}(z_i z_{i+1}-w_i\cdot w_{i+1}) + \frac{1}{2}\sum_{i=1}^{r} (\delta_i-\delta_{i-1})^2.
\end{equation}

\begin{lemma}\label{lem:4-3}
We have $Q\geq0$.
\end{lemma}

\begin{proof}
By (\ref{eq:4-g_i>=0}) and (\ref{eq:4-x_i>=|v_i|---delta_i>=0}), we have $g_i\delta_i\geq0$. By the Cauchy-Schwarz inequality and (\ref{eq:4-x_i>=|v_i|---delta_i>=0}), we have $v_i\cdot w_i\leq x_iz_i$ and $w_i\cdot w_{i+1}\leq z_iz_{i+1}$. Every summand in (\ref{eq:4-finial-expression-of-Q/2}) is $\geq0$.
\end{proof}

To analyze the $Q=0$ case, we need the following lemma about the bilinear form $B(-,-)$.

\begin{lemma}\label{lem:4-4}
If $D=th+v$ and $D'=t'h+v'$ lie in $\mathcal{P}_H$, then $B(D,D') \geq 0$. If $B(D,D')=0$ and $D \neq 0$, then $t>0$ and $D' = \frac{t'}{t} D$.
\end{lemma}

\begin{proof}
We have $t \geq \lVert v \rVert$ and $t' \geq \lVert v' \rVert$. The Cauchy-Schwarz inequality gives:
\begin{align*}
    B(D,D') = tt' - v \cdot v' \geq tt' - \lVert v \rVert \cdot \lVert v' \rVert \geq (t - \lVert v \rVert) \lVert v' \rVert \geq 0.
\end{align*}
Now assume $B(D,D')=0$ and $D\neq0$. We must have $t>0$, otherwise $0=t \geq \lVert v \rVert \geq 0$ implies $D=0$. Set $D''= D' - \frac{t'}{t}D$, then $B(D'',h) = t' - \frac{t'}{t}t=0$, therefore $D'' \in H^{\perp}$. Since $B$ is negative definite on $H^{\perp}$, we have
\begin{align*}
    0 \geq B(D'',D'') = B(D',D') + (\frac{t'}{t})^2 B(D,D) \geq 0.
\end{align*}
Therefore $0=D''=D'-\frac{t'}{t}D$.
\end{proof}

Assume $Q=0$ for the rest of this section. Every summand in (\ref{eq:4-finial-expression-of-Q/2}) vanishes. In particular, we have $\delta_0=\delta_1=\cdots=\delta_r$. Since $\delta_0=0$, we have $\delta_i=y_i-z_i=0$ for all $i$, so $B(R_i,R_i)=y_i^2-z_i^2=0$ in (\ref{eq:4-expression-of-Q}). Since $N_i$ and $R_i$ lie in $\mathcal{P}_H$, we have $B(R_i,N_i)\geq0$ and $B(R_i,R_{i+1})\geq0$ by Lemma~\ref{lem:4-4}. By (\ref{eq:4-expression-of-Q}), we have $B(R_i,N_i)=0$ and $B(R_i,R_{i+1})=0$.

Every $R_i$ is nef if $Q=0$. Indeed, assume that some $R_i$ is not nef. Let $i_0\in\{0,1,\ldots,r\}$ be the smallest integer such that $R_{i_0}$ is not nef and $y_{i_0}$ is maximal among the $y_i$ of non-nef $R_i$'s. We have $R_{i_0}\neq0$ because $R_{i_0}$ is not nef. By Lemma~\ref{lem:4-4}, we have $y_{i_0}>0$ and 
\begin{align*}
    N_{i_0} = \frac{x_{i_0}}{y_{i_0}} R_{i_0}, \quad R_{i_0+1} = \frac{y_{i_0+1}}{y_{i_0}} R_{i_0}, \quad R_{i_0-1} = \frac{y_{i_0-1}}{y_{i_0}} R_{i_0}.
\end{align*}
Here $x_{i_0}$, $y_{i_0+1}$ and $y_{i_0-1}$ are $\geq0$. We have
\begin{enumerate}
    \item $x_{i_0}=0$. Otherwise $R_{i_0}$ is positively proportional to the nef class $N_{i_0}$.
    \item $y_{i_0}-y_{{i_0}-1}>0$. Indeed, if $y_{{i_0}-1}=0$, then $y_{i_0}-y_{{i_0}-1}>0$. If $y_{{i_0}-1}>0$, then $R_{i_0-1}$ is positively proportional to $R_{i_0}$, hence $R_{i_0-1}$ is also not nef. We have $y_{i_0}-y_{{i_0}-1}\geq0$ because $y_{i_0}$ is maximal among the $y_i$ of non-nef $R_i$. It is actually $>0$ because $i_0$ is the smallest integer satisfying this.
    \item $y_{{i_0}+1}-y_{i_0}\leq0$. This follows from the choice of \(i_0\), as in (ii).
\end{enumerate}
We have a contradiction:
\begin{align*}
    0 \leq g_{i_0} =x_{i_0}-2y_{i_0}+y_{{i_0}-1}+y_{{i_0}+1} = (y_{{i_0}+1}-y_{i_0}) - (y_{i_0}-y_{{i_0}-1}) <0.
\end{align*}
Therefore every $R_i$ is nef when $Q=0$.

\begin{lemma}\label{lem:4-5}
If $Q=0$, then $b_i-b_{i+1}$ is nef for $1\leq i<r$.
\end{lemma}

\begin{proof}
If $R_i \neq 0$, then by Lemma~\ref{lem:4-4} we have 
\begin{align*}
    N_i = \frac{x_i}{y_i} R_i, \quad R_{i+1} = \frac{y_{i+1}}{y_i} R_i, \quad R_{i-1} = \frac{y_{i-1}}{y_i} R_i.
\end{align*}
Therefore
\begin{align*}
    b_i-b_{i+1}=N_i-2R_i+R_{i-1}+R_{i+1} = \frac{x_i-2y_i+y_{i-1}+y_{i+1}}{y_i} R_i = \frac{g_i}{y_i}R_i.
\end{align*}
Since $g_i\geq0$ by (\ref{eq:4-g_i>=0}), $b_i-b_{i+1}$ is a nonnegative multiple of the nef class $R_i$, hence is nef. If $R_i=0$, then $b_i-b_{i+1}=N_i+R_{i-1}+R_{i+1}$ is nef.
\end{proof}

Proposition~\ref{prop:numerical-comparison} follows from Lemma~\ref{lem:4-3} and Lemma~\ref{lem:4-5}.

%% file: A_positivity_criterion_for_line_bundles.tex
\section{A positivity criterion for line bundles}

We prove the following proposition in this section. It is applied to the setting of Lemma~\ref{lem:6-1}. As in Section~3, we use $\mathcal{P}_H$ for the closed positive cone of an ample divisor $H$. 

\begin{proposition}\label{Prop:positivity-criterion-line-bundle}
Let $X$ be a smooth projective toric variety of dimension $n\geq2$. Let $\mathcal{H}$ be a vector bundle whose restriction to every invariant curve is nef. Let $\varphi:\mathcal{H}\to\mathcal{N}$ be a morphism to a line bundle. If the non-surjective locus $Z$ of $\varphi$ is of codimension $\geq2$, then for every ample divisor $H$, we have $c_1(\mathcal{N}) \in \mathcal{P}_H$.
\end{proposition}

\begin{proof}
Take a general smooth surface $Y \subset X$ cut out by $n-2$ members of $|\ell H|$ for sufficiently large $\ell$ \cite[II, Theorem~8.18]{Har77}. Take $Y=X$ if $n=2$. Since $Y\cap Z$ is a finite set, no integral curve in $Y$ is contained in $Z$. Therefore for every integral curve $C\subset Y$, we have $\deg\mathcal{N}|_C\geq0$ by the following claim. In other words, $\mathcal{N}|_Y$ is nef. Since $[Y]=\ell^{n-2}H^{n-2}$, we have $c_1(\mathcal{N})^2H^{n-2}\geq0$ and $c_1(\mathcal{N})H^{n-1}\geq0$. The conclusion follows.
\end{proof}

\begin{claim}
For every integral curve $C\subset X$ not contained in $Z$, we have $\deg\mathcal{N}|_C\geq0$.
\end{claim}

Retain the hypotheses of Proposition~\ref{Prop:positivity-criterion-line-bundle} throughout this section. We prove the claim in the rest of this section.

The hypothesis gives nefness of $\mathcal{H}$ on invariant curves, whereas the claim concerns arbitrary integral curves. The solution is the following lemma on degenerating an integral curve $C$ to an invariant one-dimensional closed subscheme $C_n$. Here $C_n$ may be reducible and nonreduced.

\begin{lemma}\label{lem:curve-degeneration}
Every integral curve $C\subset X$ admits a sequence of flat degenerations
\begin{equation}\label{eq:5-degeneration-of-C}
    C=C_0\rightsquigarrow C_1\rightsquigarrow\cdots \rightsquigarrow C_n
\end{equation}
where $C_n$ is a $T$-invariant one-dimensional closed subscheme and $n=\dim X$. In particular, every reduced curve component of $C_n$ is an invariant curve. More precisely, for each $1\leq i\leq n$, there is a closed subscheme $\mathscr{C}_i\subset X\times\mathbb A^1$ that is projective and flat over $\mathbb A^1$ with $(\mathscr{C}_i)_1=C_{i-1}$ and $(\mathscr{C}_i)_0=C_i$. 
\end{lemma}

\begin{proof}
We use successive one-parameter limits to construct the degeneration, as in \cite[proof of Theorem~2.1]{HMP10}. Choose one-parameter subgroups $\lambda_1,\ldots,\lambda_n:\mathbb G_m\to T$ corresponding to a basis of the lattice $N$ of $T$. Starting with $C_0=C$, consider the closed immersion
\begin{align*}
    \psi_i:C_{i-1}\times\mathbb{G}_m\longrightarrow X\times\mathbb {G}_m, \qquad (x,t)\longmapsto(\lambda_i(t)x,t).
\end{align*}
Let $\mathscr{C}_i$ be the scheme-theoretic closure of $\operatorname{Im}\psi_i$ in $X\times\mathbb A^1$ and put $C_i=(\mathscr{C}_i)_0$. Choose a projective embedding $X\subset\mathbb{P}^m$. Then we have a closed subscheme $\operatorname{Im}\psi_i\subset\mathbb{P}^m\times\mathbb{G}_m$. Since $\operatorname{Im}\psi_i\cong C_{i-1}\times\mathbb{G}_m$ is flat over $\mathbb{G}_m$, \cite[III, Proposition~9.8]{Har77} shows that the scheme-theoretic closure of $\operatorname{Im}\psi_i$ in $\mathbb{P}^m\times\mathbb{A}^1$, which is precisely $\mathscr{C}_i$, is flat over $\mathbb A^1$. $\mathscr{C}_i$ is projective over $\mathbb A^1$ because it is closed in $\mathbb{P}^m\times\mathbb{A}^1$. For $t\neq0$, the fiber is
\begin{align*}
    (\mathscr{C}_i)_t = \{ (\lambda_i(t)x,t) \mid x \in C_{i-1} \} \cong \lambda_i(t)C_{i-1},
\end{align*}
which is a closed subscheme of $X$. In particular, we have $(\mathscr{C}_i)_1=C_{i-1}$. Constancy of the Hilbert polynomial in a projective flat family shows that every $C_i$ has dimension one \cite[III, Corollary~9.10]{Har77}. The degeneration is illustrated in Figure~\ref{figure:the curve-degeneration}. 

\begin{figure}[htbp]
  \centering
  \begin{tikzpicture}[
    x=0.95cm,y=0.95cm,
    line cap=round,line join=round,
    boundary/.style={line width=0.7pt},
    fiber/.style={line width=0.95pt},
    map/.style={-{Latex[length=2.5mm]},line width=0.8pt},
    every node/.style={font=\small}
  ]
    % The total space: one upper and one lower edge.
    \draw[boundary] (0,0.2)--(0,5.1)
      .. controls (3,4.55) and (8,5.65) .. (11,5.1)
      --(11,0.2)
      .. controls (8,0.85) and (3,-0.5) .. (0,0.2);
    \node[right=7pt] at (11,2.6) {$\mathscr C_i$};

    % The special fiber over 0.
    \draw[fiber] (3,4.45)
      .. controls (3,3.15) and (2.65,2.05) .. (1.8,1.55);
    \draw[fiber] (1.65,2.75)
      .. controls (2.8,2.45) and (3,1.55) .. (3,0.55);
    \node[anchor=west] at (0.3,4.05)
      {$(\mathscr C_i)_0=C_i$};

    % The fiber over 1.
    \draw[fiber] (5.55,4.45)
      .. controls (5.65,3.25) and (4.9,2.95) .. (4.95,2.3)
      .. controls (5,1.7) and (5.65,1.55) .. (5.65,0.55);
    \node[anchor=west] at (5.8,4.05)
      {$(\mathscr C_i)_1=C_{i-1}$};

    % Degeneration toward the special fiber.
    \draw[map,decorate,
      decoration={
        snake,
        amplitude=0.6mm,
        segment length=3mm,
        pre length=1mm,
        post length=2mm
      }]
      (4.85,3.8)--(3.4,3.8);

    % The fiber over t, clear of the lower boundary.
    \draw[fiber] (9.45,4.55)
      .. controls (9.35,3.3) and (9.6,2.05) .. (9.55,0.95);
    \node[anchor=east] at (9.1,3.1)
      {$(\mathscr C_i)_t$};

    % Projection to the affine line.
    \draw[map] (5.5,-0.45)--(5.5,-1.95);
    \draw[boundary] (0.5,-2.65)--(11,-2.65);

    \foreach \x/\label in {2.65/0,5.6/1,9.5/t} {
      \fill (\x,-2.65) circle (1.6pt);
      \node[below=5pt] at (\x,-2.65) {$\label$};
    }
    \node[right=7pt] at (11,-2.65) {$\mathbb A^1$};
  \end{tikzpicture}

  \caption{Degeneration of the curve $C_{i-1}$ to $C_i$.}
  \label{figure:the curve-degeneration}
\end{figure}
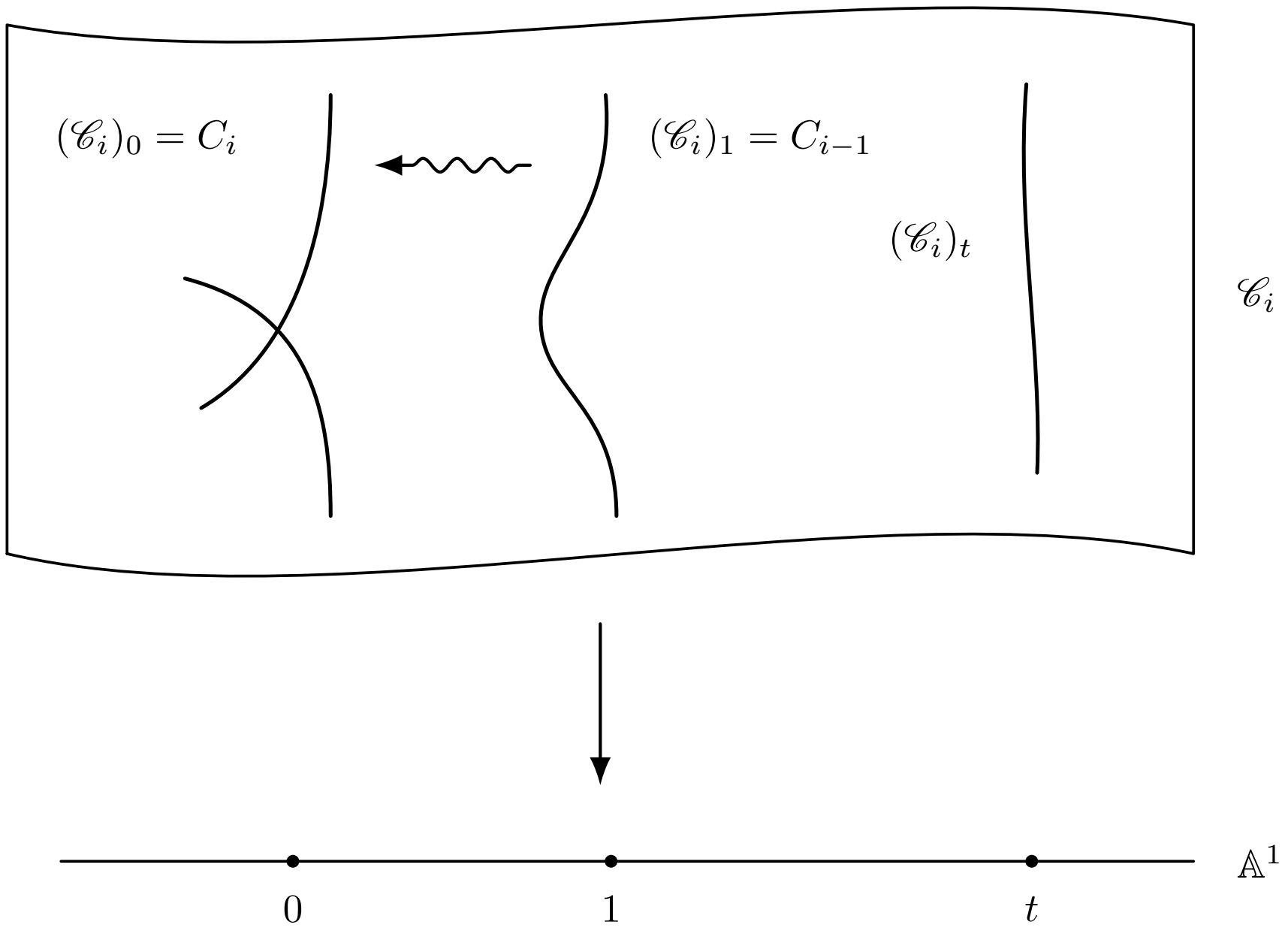

We claim that $C_n$ is invariant under $\lambda_1,\ldots,\lambda_n$, hence is $T$-invariant. Indeed, we prove by induction that $C_i$ is invariant under $\lambda_1,\ldots,\lambda_i$. For $a\in \mathbb{G}_m$, consider the automorphism 
\begin{align*}
    \alpha_i^a:X\times\mathbb{A}^1\rightarrow X\times\mathbb{A}^1,\quad (x,t)\longmapsto(\lambda_i(a)x,at).
\end{align*}
For $(\lambda_i(t)x,t)\in(\mathscr{C}_i)_t$ with $t\neq0$, we have $\alpha_i^a(\lambda_i(t)x,t) =(\lambda_i(at)x,at)\in(\mathscr{C}_i)_{at}$, so that $\alpha_i^a$ restricts to an automorphism of the punctured family $\mathscr{C}_i|_{\mathbb{G}_m}$, thus $\alpha_i^a$ restricts to an automorphism of its scheme-theoretic closure $\mathscr{C}_i$, and it preserves the special fiber $(\mathscr{C}_i)_0$. Since $\alpha_i^a$ acts by $\lambda_i(a)$ on $(\mathscr{C}_i)_0$, $C_i=(\mathscr{C}_i)_0$ is invariant under $\lambda_i$.

For $j<i$ and $a\in\mathbb{G}_m$, the induction hypothesis gives $\lambda_j(a)C_{i-1}=C_{i-1}$. Now we consider
\begin{align*}
    \beta_j^a:X\times\mathbb{A}^1\rightarrow X\times\mathbb{A}^1,\quad (x,t)\longmapsto(\lambda_j(a)x,t).
\end{align*}
For $(\lambda_i(t)x,t)\in(\mathscr{C}_i)_t$ with $x\in C_{i-1}$and $t\neq0$, we have
\begin{align*}
    \beta_j^a(\lambda_i(t)x,t) = (\lambda_j(a)\lambda_i(t)x,t) = \alpha_i^t(\lambda_j(a)x,1) \in (\mathscr{C}_i)_{t}.
\end{align*}
Here $(\lambda_j(a)x,1)\in(\mathscr{C}_i)_1=C_{i-1}$ by the induction hypothesis. Therefore $\beta_j^a$ also preserves the punctured family and hence its closure. It follows that $C_i$ is invariant under $\lambda_j$ as above.
\end{proof}

\begin{remark}
To make the geometry of the degeneration more transparent, we describe the torus action on closed points in the proof of Lemma~\ref{lem:curve-degeneration}. Although the intermediate schemes $C_i$ may be nonreduced, one can prove the same identities as equalities of morphisms using the action law and the commutativity of $T$.
\end{remark}

Let $\pi:P=\mathbb{P}_X(\mathcal{H})\rightarrow X$ and write $\mathcal{L}=\mathcal{O}_P(1)$. Let $D$ be a possibly nonreduced closed subscheme of $X$. We use $\pi^{-1}(D)$ to denote the scheme-theoretic inverse image. To be more precise, we have $\pi^{-1}(D) := D\times_X P \cong \mathbb{P}_D(\mathcal{H}|_D)$. 

Take an ample line bundle $\mathcal{A}$ on $X$ such that $\mathcal{B}=\mathcal{L}\otimes\pi^*\mathcal{A}$ is ample on $P$. Such $\mathcal{A}$ exists by taking a sufficiently positive twist of $\mathcal{H}$, see \cite[II, Theorem~5.17]{Har77} and \cite[Corollary~2.3 and Proposition~3.2]{Har66}. Set
\begin{align*}
    \mathcal{M}_q = \mathcal{L}^{\otimes q} \otimes\pi^*\mathcal{A} = \mathcal{L}^{\otimes {q-1}}\otimes\mathcal{B}, \quad q\geq1.
\end{align*}
The nefness of $\mathcal{H}$ on invariant curves now gives the ampleness of $\mathcal{M}_q$ on $\pi^{-1}(C_n)$:

\begin{lemma}
Let $C$ be an integral curve on $X$ and $C_n$ be the degeneration of $C$ in (\ref{eq:5-degeneration-of-C}). Then $\mathcal M_q|_{\pi^{-1}(C_n)}$ is ample. 
\end{lemma}

\begin{proof}
We may assume $\pi^{-1}(C_n)$ is reduced because ampleness can be checked on the reduction \cite[Proposition~4.2]{Har66}. The line bundle $\mathcal{L}|_{\pi^{-1}(C_n)}$ is nef. Indeed, we need to prove $\mathcal{L}|_{\Gamma}$ is nef for every integral curve $\Gamma$ in $\pi^{-1}(C_n)$. If $\Gamma$ maps to a point, then $\Gamma$ is contained in a fiber of $\pi$ isomorphic to $\mathbb{P}^{s-1}$ where $s=\operatorname{rk}\mathcal{H}$, and $\mathcal{L}|_{\Gamma}$ is the restriction of $\mathcal{O}_{\mathbb{P}^{s-1}}(1)$ to $\Gamma$. If $\Gamma$ maps onto a curve $C'\subset C_n$, then $C'$ is an invariant curve of $X$. We have $\Gamma \subset\pi^{-1}(C')\cong \mathbb{P}_{C'}(\mathcal{H}|_{C'})$ and 
\begin{align*}
    \mathcal{L}|_{\Gamma} = \mathcal{O}_P(1)|_{\Gamma} = \mathcal{O}_{\mathbb{P}_{C'}(\mathcal{H}|_{C'})}(1)|_{\Gamma},
\end{align*}
so that $\mathcal{L}|_{\Gamma}$ is nef because $\mathcal{H}|_{C'}$ is nef. Since $\mathcal{L}|_{\pi^{-1}(C_n)}$ is nef, $\mathcal M_q|_{\pi^{-1}(C_n)}$ is ample.
\end{proof}

Now we go backward in the degeneration (\ref{eq:5-degeneration-of-C}). The dream is that $\mathcal{M}_q|_{\pi^{-1}(C)}$ is ample for every $q\geq1$. Unfortunately, this is not true. However, we can prove that for every $q\geq1$, $\mathcal{M}_q$ is ample on some translate of $C$ in the sense of the following lemma. 

\begin{lemma}
Let $C$ be an integral curve on $X$. Then
\begin{align*}
    U_q = \{ \tau \in T \mid \mathcal{M}_q|_{\pi^{-1}(\tau C)} \text{ is ample} \}
\end{align*}
is a nonempty open subset of $T$.
\end{lemma}

\begin{proof}
For a fixed $q$, we show by descending induction on $i$ that $\mathcal{M}_q|_{\pi^{-1}(\tau C_i)}$ is ample for some $\tau\in T$. For $i=n$, take $\tau=1$ and the previous lemma gives the result. Assume that the assertion holds for $i$, so there exists $\tau_i \in T$ such that $\mathcal{M}_q|_{\pi^{-1}(\tau_i C_i)}$ is ample. Translate the family $\mathscr{C}_i \subset X\times\mathbb{A}^1$ by $\tau_i$ in the $X$-factor and denote this new family by $\mathscr{C}_i^{\tau_i}$. We have
\begin{align*}
    (\mathscr{C}_i^{\tau_i})_0 = \tau_i C_i, \quad (\mathscr{C}_i^{\tau_i})_t=\tau_i\lambda_i(t)C_{i-1} \text{ for }t\neq0.
\end{align*}
Consider the projective family $\mathscr{P}_i\rightarrow\mathbb{A}^1$ defined by the following diagram:
\[
\xymatrix{
\mathscr{P}_i = P \times_X \mathscr{C}_i^{\tau_i} \ar[r]^-{\rho_i} \ar[d] & P \ar[d]^-{\pi} \\
\mathscr{C}_i^{\tau_i} \ar[r] \ar[d] & X\\
\mathbb{A}^1 &
}
\]
The fibers of $\mathscr{P}_i\rightarrow\mathbb{A}^1$ are
\begin{align*}
    (\mathscr{P}_i)_0=\pi^{-1}(\tau_i C_i), \quad (\mathscr{P}_i)_t=\pi^{-1}(\tau_i\lambda_i(t)C_{i-1}) \text{ for } t\neq0.
\end{align*}
The pullback $\rho_i^*\mathcal{M}_q$ is ample on the special fiber because $\rho_i^*\mathcal{M}_q |_{(\mathscr{P}_i)_0} \cong \mathcal{M}_q|_{\pi^{-1}(\tau_i C_i)}$. By openness of ampleness \cite[Proposition~4.4]{Har66}, on the nearby fibers,
\begin{align*}
    \rho_i^*\mathcal{M}_q|_{(\mathscr{P}_i)_t} \cong \mathcal{M}_q|_{\pi^{-1}(\tau_i\lambda_i(t)C_{i-1})} \quad\text{is ample}.
\end{align*}
Taking $\tau_{i-1}=\tau_i\lambda_i(t)$ proves the induction step. In particular, $U_q$ is nonempty by applying the induction result to $C_0=C$.

Openness of $U_q$ is proved using a similar method. Let $\mu:T\times C\rightarrow X$, $(\tau,x)\mapsto\tau x$. Consider the projective family $\mathscr{P}_C\rightarrow T$ defined by the following diagram
\[
\xymatrix{
\mathscr{P}_C=T\times C \times_X P \ar[r]^-{\rho} \ar[d] & P \ar[d]^-{\pi} \\
T\times C \ar[r]_{\mu} \ar[d] & X \\
T &
}
\]
Take $\tau_0\in U_q$. We have $\rho^*\mathcal{M}_q|_{(\mathscr{P}_C)_{\tau_0}}\cong\mathcal{M}_q|_{\pi^{-1}(\tau_0 C)}$, which is ample by the choice of $\tau_0$. By openness of ampleness, there is an open neighborhood of $\tau_0$ contained in $U_q$. 
\end{proof}

Now we pass the positivity of $\mathcal{M}_q|_{\pi^{-1}(\tau C)}$ to $\mathcal{N}$ via the morphism $\varphi$ to prove the claim.

\begin{proof}[Proof of the Claim]
Since $C\not\subset Z$, we can take $x\in C\setminus Z$. The set $U_Z=\{\tau\in T:\tau x\notin Z\}$ is open and nonempty. Since $T$ is irreducible, we may choose a point $\tau\in U_q\cap U_Z$. Let $\nu:\widetilde{\tau C}\to X$ be the normalization of $\tau C$. The curve $\tau C$ is not contained in $Z$, so the non-surjective locus of $\mathcal{H}|_{\tau C} \rightarrow \mathcal{N}|_{\tau C}$ consists of finitely many points. The same holds for $\nu^*\varphi:\nu^*\mathcal{H}\rightarrow\nu^*\mathcal{N}$, therefore the image of $\nu^*\varphi$ is $\nu^*\mathcal{N}(-D)$ for some $D\geq0$. By \cite[II, Proposition~7.12]{Har77}, it induces a proper morphism
\begin{align*}
    \sigma: \widetilde{\tau C} \rightarrow \mathbb{P}_{\widetilde{\tau C}}(\nu^*\mathcal{H}) \rightarrow \mathbb{P}_{\tau C}(\mathcal{H}|_{\tau C})\cong\pi^{-1}(\tau C),
\end{align*}
such that $\sigma^*(\mathcal{L}|_{\pi^{-1}(\tau C)}) \cong \nu^*\mathcal{N}(-D)$. We have the following commutative diagram
\begin{align*}
\xymatrix@C=2.6em@R=3.6em{
& \mathbb P_{\widetilde{\tau C}}(\nu^*\mathcal H) \ar[r] \ar[d] & \mathbb P_{\tau C}(\mathcal H|_{\tau C}) \ar[r] \ar[d] & \mathbb P_X(\mathcal H) \ar[d]^{\pi} \\
\widetilde{\tau C}\ar@{=}[r] \ar[ur] \ar@/^5pc/[urr]^{\sigma} \ar@/_2.5pc/[rrr]_{\nu} & \widetilde{\tau C} \ar[r] & \tau C \ar[r] & X
}
\end{align*}
Therefore
\begin{align*}
    \sigma^* \mathcal{M}_q|_{\pi^{-1}(\tau C)} = \sigma^* (\mathcal{L}^{\otimes q} \otimes \pi^*\mathcal{A})|_{\pi^{-1}(\tau C)} \cong \nu^*\mathcal{N}(-D)^{\otimes q} \otimes \nu^*\mathcal{A}.
\end{align*}
Since $\mathcal{M}_q|_{\pi^{-1}(\tau C)}$ is ample, $\sigma^* \mathcal{M}_q|_{\pi^{-1}(\tau C)}$ is nef and we have
\begin{align*}
    q\deg(\mathcal{N}|_{\tau C})+\deg(\mathcal{A}|_{\tau C}) &= q\deg\nu^*\mathcal{N}+\deg\nu^*\mathcal{A} \\
    &\geq q\deg\nu^*\mathcal{N}(-D)+\deg\nu^*\mathcal{A} \\
    &= \deg (\nu^*\mathcal{N}(-D)^{\otimes q} \otimes \nu^*\mathcal{A}) \\
    &= \deg\sigma^*\mathcal{M}_q|_{\pi^{-1}(\tau C)} \geq0.
\end{align*}
Every line bundle $\mathcal{R}$ on the toric variety $X$ satisfies $\tau^*\mathcal{R}\cong\mathcal{R}$, so $\deg \mathcal{R}|_{\tau C} = \deg (\mathcal{\tau^*R}|_{C}) = \deg \mathcal{R}|_C$. Therefore we have 
\begin{align*}
    q\deg(\mathcal{N}|_C)+\deg(\mathcal{A}|_C) = q\deg(\mathcal{N}|_{\tau C})+\deg(\mathcal{A}|_{\tau C}) \geq0, \quad \text{ for every } q\geq1.
\end{align*}
Letting $q\rightarrow+\infty$ gives $\deg(\mathcal{N}|_C)\geq0$.
\end{proof}

%% file: Proof_of_main_theorem.tex
\section{Proof of Theorem~\ref{thm:main-theorem}}

Retain the hypotheses of Theorem~\ref{thm:main-theorem}. We may assume $n=\dim X\geq2$ and $r=\operatorname{rk}\mathcal{E}\geq2$ because the cases $n=1$ and $r=1$ are immediate. Put $a_i=c_1(\mathcal{L}_i)$. Let $H$ be a fixed ample divisor and let $\mathcal{P}_H$ be the closed positive cone of $H$ as in Section~3. Let
\begin{align*}
    0=\mathcal{E}_0 \subset \mathcal{E}_1 \subset \cdots \subset \mathcal{E}_m = \mathcal{E}, \qquad \mathcal{Q}_j = \mathcal{E}_j / \mathcal{E}_{j-1}
\end{align*}
be the $H$-slope Harder--Narasimhan filtration. We will continue to use the notation  $q_j$, $s_j$ and $b_i$ as in Section 2.3. Set $R_0=0$ and $R_i=\sum_{j=1}^i(a_j-b_j)$ for $i=1,\ldots,r$. We have $R_r=0$. Indeed, by Corollary~\ref{cor:2-2} and additivity of $c_1$, we have
\begin{align*}
    \sum_{i=1}^r a_i = c_1(\mathcal{F}) = c_1(\mathcal{E}) = \sum_{j=1}^m c_1(\mathcal{Q}_j) = \sum_{j=1}^m q_j \frac{c_1(\mathcal{Q}_j)}{q_j} = \sum_{i=1}^r b_i.
\end{align*}

As in Lemma~\ref{lem:motivation-formula}, we have
\begin{equation}\label{eq:6-1}
    2(c_2(\mathcal{E}) - c_2(\mathcal{F}))H^{n-2} = \sum_{j=1}^m \frac{1}{q_j} \Delta(\mathcal{Q}_j)H^{n-2} + \sum_{i=1}^r (a_i^2-b_i^2)H^{n-2}.
\end{equation}
By Proposition~\ref{prop:toric-bogomolov}, the first term on the right hand side is $\geq0$. For the second term to be $\geq0$, it remains to verify the hypotheses of Proposition~\ref{prop:numerical-comparison}. The difficult part is to prove $R_i \in \mathcal{P}_H$, which is what we do in the following lemmas.

\begin{lemma}\label{lem:6-1}
For $s=s_j$, with $0\leq j\leq m$, put
\begin{align*}
    \mathcal{H}_s = (\bigwedge^s\mathcal{E})^\vee \otimes \left( \bigotimes_{i=1}^s \mathcal{L}_i \right),\qquad \mathcal{N}_s=(\det\mathcal E_j)^{-1} \otimes \left( \bigotimes_{i=1}^s \mathcal{L}_i \right).
\end{align*}
Then the restriction of $\mathcal{H}_s$ to every invariant curve is nef and $\mathcal{N}_s$ is a line bundle with $c_1(\mathcal{N}_s)=R_s$. Moreover, the canonical morphism $\varphi:\mathcal{H}_s\to\mathcal{N}_s$ has a non-surjective locus $Z$ of codimension $\geq2$. 
\end{lemma}

\begin{proof}
Let $C\cong\mathbb{P}^1$ be an invariant curve. Then $\deg\mathcal{L}_1|_C \geq \cdots \geq \deg\mathcal{L}_r|_C$ by nef ordering. By uniformity, we have 
\begin{align*}
    \bigwedge^s \mathcal{E}|_C \cong \bigwedge^s \left( \bigoplus_{i=1}^r\mathcal{L}_i|_C \right) \cong \bigoplus_{|I|=s} \bigotimes_{i \in I}\mathcal{L}_i|_C
\end{align*}
and the highest degree summand is $\bigotimes_{i=1}^s \mathcal{L}_i|_C$. Therefore the lowest degree summand in $\mathcal{H}_s|_C$ is $(\bigotimes_{i=1}^s \mathcal{L}_i|_C)^{\vee} \otimes (\bigotimes_{i=1}^s \mathcal{L}_i|_C)\cong\mathcal{O}_C$. We conclude that $\mathcal{H}_s|_C$ is nef.

By the definition of $b_1,\ldots,b_r$, we have 
\begin{align*}
    c_1(\mathcal{E}_j) = \sum_{i=1}^j c_1(\mathcal{Q}_i) = \sum_{i=1}^j q_i \frac{c_1(\mathcal{Q}_i)}{q_i} = \sum_{i=1}^{s_j} b_i = \sum_{i=1}^s b_i,
\end{align*}
so that $c_1(\mathcal{N}_s) = \sum_{i=1}^s a_i - c_1(\mathcal{E}_j) = \sum_{i=1}^s (a_i-b_i) =R_s$.

The canonical morphism $\varphi:\mathcal{H}_s \rightarrow \mathcal{N}_s$ is induced from $\mathcal{E}_j \subset \mathcal{E}$ by taking the determinant $\det\mathcal{E}_j=(\bigwedge^s\mathcal{E}_j)^{\vee\vee}$, dualizing and tensoring with $\bigotimes_{i=1}^s \mathcal{L}_i$. Since $\mathcal{E}_j \subset \mathcal{E}$ is saturated, $\mathcal{E} / \mathcal{E}_j$ is torsion free. There exists an open subset $U$ of $X$ such that $\operatorname{codim} X\setminus U \geq 2$ and $\left( \mathcal{E} / \mathcal{E}_j \right)|_U$ is locally free. Since $\mathcal{E}_j|_U \subset \mathcal{E}|_U$ is a subbundle, $\varphi|_U:\mathcal{H}_s|_U \rightarrow \mathcal{N}_s|_U$ is surjective.
\end{proof}

\begin{lemma}\label{lem:6-2}
$R_i \in \mathcal{P}_H$ for $i=1,\ldots,r$.
\end{lemma}

\begin{proof}
By Proposition~\ref{Prop:positivity-criterion-line-bundle} and Lemma~\ref{lem:6-1}, we have $R_s \in \mathcal{P}_H$ for $s=s_j$ with $0\leq j \leq m$.

On the block $s_{j-1}=p< i < q=s_j$, write $b=b_i=\frac{c_1(\mathcal{Q}_j)}{q_j}$. Then
\begin{align*}
    R_i - R_p = \sum_{u=p+1}^i a_u - (i-p)b, \quad R_q-R_i = \sum_{v=i+1}^q a_v - (q-i)b.
\end{align*}
Multiplying these identities by $q-i$ and $i-p$, respectively, and subtracting eliminates $b$. We have
\begin{align*}
    (q-p)R_i = (q-i)R_p + (i-p)R_q +  \sum_{u=p+1}^{i}\sum_{v=i+1}^{q}(a_u-a_v).
\end{align*}
Every $a_u-a_v$ in the last sum is nef by the nef ordering hypothesis, hence belongs to $\mathcal P_H$. $R_p=R_{s_{j-1}}$ and $R_q=R_{s_j}$ are in $\mathcal{P}_H$. Convexity of $\mathcal{P}_H$ gives $R_i \in \mathcal{P}_H$.
\end{proof}

\begin{proof}[Proof of Theorem~\ref{thm:main-theorem}~$(1)$]
All hypotheses of Proposition~\ref{prop:numerical-comparison} hold: (i) $N_i=a_i-a_{i+1}$ is nef by the nef ordering hypothesis. (ii) If $b_i=b_{i+1}$, then $(b_i-b_{i+1})H^{n-1}=0$. If $b_i \neq b_{i+1}$, then we must have $b_i=\frac{c_1(\mathcal{Q}_j)}{q_j}$ and $b_{i+1}=\frac{c_1(\mathcal{Q}_{j+1})}{q_{j+1}}$. Therefore $(b_i-b_{i+1})H^{n-1} = \mu_H(\mathcal{Q}_j) - \mu_H(\mathcal{Q}_{j+1})>0$. (iii) We have $R_r=0$ and $R_i \in \mathcal{P}_H$ for $1\leq i <r$ by Lemma \ref{lem:6-2}.

By Proposition~\ref{prop:numerical-comparison}, the second term on the right hand side of (\ref{eq:6-1}) is $\geq0$. Therefore 
\begin{equation}\label{eq:6-2}
    (c_2(\mathcal{E})-c_2(\mathcal{F})) H^{n-2} \geq0
\end{equation}
Notice that if $n=2$, then (\ref{eq:6-2}) becomes $\deg (c_2(\mathcal{E})-c_2(\mathcal{F})) \geq0$ and we have $c_2(\mathcal{E})-c_2(\mathcal{F})\geq0$. Now assume that $n\geq3$. Let $S$ be an invariant surface of $X$. Then $S$ is a smooth projective toric surface and $\mathcal{E}|_S$ is a vector bundle that is uniform of type $(\mathcal{L}_1|_S,\ldots,\mathcal{L}_r|_S)$ with nef ordering, because an invariant curve of $S$ is also an invariant curve of $X$ and restriction preserves nefness. By the $n=2$ case, we have
\begin{equation}\label{eq:6-3}
    (c_2(\mathcal{E})-c_2(\mathcal{F}))|_S = c_2(\mathcal{E}|_S)-c_2(\mathcal{F}|_S)\geq0 \text{ in } \mathrm{CH}^2(S)\cong\mathbb{Z}.
\end{equation}
On a complete toric variety $X$, every effective $2$-cycle is rationally equivalent to a nonnegative combination of the invariant surfaces of $X$ \cite{FS97}, \cite{FMSS95}. Therefore (\ref{eq:6-3}) implies that $c_2(\mathcal{E})-c_2(\mathcal{F})$ is a nef class in $\mathrm{CH}^2(X)$. Since $X$ is a smooth and projective toric variety, \cite[Theorem~5.2]{Huh18} implies that every nef class is effective, so that $c_2(\mathcal{E})-c_2(\mathcal{F})\geq0$.
\end{proof}

Our next task is to prove Theorem~\ref{thm:main-theorem}~(2). We only need to prove the if part. We assume that $c_2(\mathcal{E})=c_2(\mathcal{F})$ for the rest of this section. Now (\ref{eq:6-1}) becomes
\begin{align*}
    \sum_{j=1}^m \frac{1}{q_j} \Delta(\mathcal{Q}_j)H^{n-2} + \sum_{i=1}^r (a_i^2-b_i^2)H^{n-2} = 0.
\end{align*}
Proposition~\ref{prop:toric-bogomolov} and Proposition~\ref{prop:numerical-comparison} give
\begin{align}\label{eq:6-equality-case}
    \sum_{i=1}^r (a_i^2-b_i^2)H^{n-2} =0,\quad \Delta(\mathcal{Q}_j)H^{n-2} =0 \text{ for } j=1,\ldots,m.
\end{align}
Since the equality holds in Proposition \ref{prop:numerical-comparison}, we have:

\begin{lemma}\label{lem:b_i-b_i+1-is-nef}
    $b_i-b_{i+1}$ is nef for $i=1,\ldots,r-1$.
\end{lemma}

We wish to apply Proposition \ref{prop:toric-bogomolov} to $\Delta(\mathcal{Q}_j)H^{n-2} =0$, so we need to show $\mathcal{Q}_j$ is reflexive. We do this by examining the reflexive hull of $\mathcal{Q}_j$.

\begin{lemma}\label{lem:reflexive-hull-of-Q}
$\mathcal{Q}_j^{\vee\vee}\cong \mathcal{M}_j^{\oplus q_j}$ for some line bundle $\mathcal{M}_j$, and at every scheme point $x\in X$ of codimension two, we have $\operatorname{depth}\mathcal{Q}_{j,x}=2$.
\end{lemma}

\begin{proof}
$\mathcal{G}= \mathcal{Q}_j^{\vee\vee} / \mathcal{Q}_j$ is supported in codimension $\geq2$. By \cite[Chapter~15]{Ful13}, we have
\begin{align*}
    \operatorname{ch}_2(\mathcal{G}) = \sum_{\operatorname{codim}Z=2} \operatorname{length} (\mathcal{G}_{\eta_Z}) [Z] \geq 0.
\end{align*}
Here $\eta_Z$ is the generic point of $Z$. By additivity of $\operatorname{ch}_2$ and (\ref{eq:ch_2-Delta-formula}), we have
\begin{align*}
    2\operatorname{ch}_2(\mathcal{G}) = 2\operatorname{ch}_2(\mathcal{Q}_j^{\vee\vee}) - 2\operatorname{ch}_2(\mathcal{Q}_j) = \frac{\Delta(\mathcal{Q}_j)}{q_j} - \frac{\Delta(\mathcal{Q}_j^{\vee\vee})}{q_j}.
\end{align*}
By (\ref{eq:6-equality-case}), we have 
\begin{align*}
    0 = \Delta(\mathcal{Q}_j)H^{n-2} = \Delta(\mathcal{Q}_j^{\vee\vee})H^{n-2} + 2q_j \operatorname{ch}_2(\mathcal{G})H^{n-2}.
\end{align*}
$\mathcal{Q}_j^{\vee\vee}$ is an $H$-semistable reflexive sheaf. We have $\Delta(\mathcal{Q}_j^{\vee\vee})H^{n-2} \geq 0$ by Proposition~\ref{prop:toric-bogomolov} and $\operatorname{ch}_2(\mathcal{G})H^{n-2} \geq 0$ because $\operatorname{ch}_2(\mathcal{G})$ is an effective cycle. Therefore we have $\Delta(\mathcal{Q}_j^{\vee\vee})H^{n-2} = 0$ and $\operatorname{ch}_2(\mathcal{G})H^{n-2} =0$.

Proposition~\ref{prop:toric-bogomolov} gives $\mathcal{Q}_j^{\vee\vee}\cong \mathcal{M}_j^{\oplus q_j}$ for some line bundle $\mathcal{M}_j$. Since $\operatorname{ch}_2(\mathcal{G})$ is an effective cycle, $\operatorname{ch}_2(\mathcal{G})H^{n-2} = 0$ implies $\operatorname{ch}_2(\mathcal{G})=0$, thus $\mathcal{G}= \mathcal{Q}_j^{\vee\vee} / \mathcal{Q}_j$ is supported in codimension $\geq3$. Therefore $\mathcal{Q}_j$ and $\mathcal{Q}_j^{\vee\vee}$ agree at all points of codimension two. If $\dim \mathcal{O}_{X,x}=2$ for a scheme point $x \in X$, then $\mathcal{Q}_{j,x} \cong (\mathcal{Q}_j^{\vee\vee})_x \cong \mathcal{M}_{j,x}^{\oplus q_j}$ is a free $\mathcal{O}_{X,x}$-module, hence $\operatorname{depth} \mathcal{Q}_{j,x} = \dim\mathcal{O}_{X,x} =2$.
\end{proof}

\begin{lemma}\label{lem:reflexiveness-of-Q}
$(1)$ $\mathcal{E}_j$ is locally free and $\mathcal{Q}_j$ is reflexive.

$(2)$ $\mathcal{Q}_j \cong \mathcal{M}_j^{\oplus q_j}$ for some line bundle $\mathcal{M}_j$ on $X$.

$(3)$ $\mathcal{M}_j \otimes \mathcal{M}_{j'}^{-1}$ is nef for $j<j'$.
\end{lemma}

\begin{proof}
(1) We prove by induction on $j$. For $j=1$, we have $\mathcal{Q}_1=\mathcal{E}_1$, which is reflexive. By Lemma \ref{lem:reflexive-hull-of-Q}, $\mathcal{E}_1 = \mathcal{Q}_1 \cong \mathcal{Q}_1^{\vee\vee} \cong \mathcal{M}_1^{\oplus q_1}$ for some line bundle $\mathcal{M}_1$.

Now assume that $\mathcal{E}_{j-1}$ is locally free and $\mathcal{Q}_{j-1}$ is reflexive. Recall that a torsion free sheaf $\mathcal{F}$ is reflexive if and only if $\operatorname{depth}\mathcal{F}_x\geq 2$ at every scheme point $x\in X$ of codimension at least two \cite[Proposition~1.3]{Har80}. If $\dim \mathcal{O}_{X,x}=2$, then $\operatorname{depth}\mathcal{Q}_{j,x}=2$ by Lemma~\ref{lem:reflexive-hull-of-Q}. If $\dim \mathcal{O}_{X,x}=c\geq3$, then $\operatorname{depth}\mathcal{E}_{j-1,x}=\dim\mathcal{O}_{X,x}=c$ because $\mathcal{E}_{j-1}$ is locally free, and $\operatorname{depth}\mathcal{E}_{j,x}\geq2$ because $\mathcal{E}_j$ is reflexive. From the exact sequence
\begin{align*}
    0 \longrightarrow \mathcal{E}_{j-1,x} \longrightarrow \mathcal{E}_{j,x} \longrightarrow \mathcal{Q}_{j,x} \longrightarrow 0,
\end{align*}
we have $\operatorname{depth}\mathcal{Q}_{j,x}\geq\min\{\operatorname{depth}\mathcal{E}_{j,x},\operatorname{depth}\mathcal{E}_{j-1,x}-1\}\geq\min\{2,c-1\}=2$. Therefore $\mathcal{Q}_j$ is reflexive. By Lemma \ref{lem:reflexive-hull-of-Q}, $\mathcal{Q}_j\cong\mathcal{Q}_j^{\vee\vee}\cong\mathcal{M}_j^{\oplus q_j}$ for some line bundle $\mathcal{M}_j$. Since $\mathcal{E}_{j-1}$ and $\mathcal{Q}_j$ are locally free, their extension $\mathcal{E}_j$ is locally free.

(2) Immediate from (1) and Lemma \ref{lem:reflexive-hull-of-Q}.

(3) If $s_{j-1} < i \leq s_j$, then
\begin{align*}
    b_i = \frac{c_1(\mathcal{Q}_j)}{q_j} = \frac{c_1(\mathcal{M}_j^{\oplus q_j})}{q_j} = c_1(\mathcal{M}_j).
\end{align*}
Similarly, if $s_{j} < i \leq s_{j+1}$, then $b_i = c_1(\mathcal{M}_{j+1})$. By Lemma~\ref{lem:b_i-b_i+1-is-nef}, $b_{s_j} - b_{s_j+1}$ is nef, thus $\mathcal{M}_j \otimes \mathcal{M}_{j+1}^{-1}$ is nef. (3) follows immediately.
\end{proof}

\begin{proof}[Proof of Theorem~\ref{thm:main-theorem}~$(2)$]
We split the H-N filtration of $\mathcal{E}$ inductively. By Lemma~\ref{lem:reflexiveness-of-Q}, $\mathcal{E}_1 = \mathcal{Q}_1 \cong \mathcal{M}_1^{\oplus q_1}$ is split. Assume that $\mathcal{E}_{j-1}$ splits as $\mathcal{E}_{j-1} \cong \mathcal{M}_1^{\oplus q_1} \oplus \cdots \oplus \mathcal{M}_{j-1}^{\oplus q_{j-1}}$. We have a short exact sequence
\begin{align*}
    0 \longrightarrow \mathcal{E}_{j-1} \longrightarrow \mathcal{E}_j \longrightarrow \mathcal{Q}_j \longrightarrow 0.
\end{align*}
The summands in $\operatorname{Ext}_X^1 (\mathcal{Q}_j,\mathcal{E}_{j-1})$ are $\operatorname{Ext}_X^1 ( \mathcal{M}_j , \mathcal{M}_i) \cong H^1(X, \mathcal{M}_i \otimes \mathcal{M}_j^{-1})$ for $1\leq i \leq j-1$. By Lemma~\ref{lem:reflexiveness-of-Q}, $\mathcal{M}_i \otimes \mathcal{M}_j^{-1}$ is nef for $i <j$, therefore these summands are zero by Demazure vanishing \cite[Theorem~9.2.3]{CLS11}. Thus the sequence is split and we have
\begin{align*}
    \mathcal{E}_j \cong \mathcal{E}_{j-1} \oplus \mathcal{Q}_j \cong \mathcal{M}_1^{\oplus q_1} \oplus \cdots \oplus \mathcal{M}_j^{\oplus q_j}.
\end{align*}
Induction on $j$ gives $\mathcal{E} = \mathcal{E}_m \cong \bigoplus_{j=1}^m \mathcal{M}_j^{\oplus q_j}$. Therefore $\mathcal{E}$ is also uniform of type 
\begin{align*}
    (\mathcal{M}_1,\ldots,\mathcal{M}_1,\ldots,\mathcal{M}_m,\ldots,\mathcal{M}_m)
\end{align*}
with nef ordering. We have $\mathcal{E} \cong \bigoplus_{j=1}^m \mathcal{M}_j^{\oplus q_j} \cong \bigoplus_{i=1}^r\mathcal{L}_i$ by Corollary~\ref{cor:2-2}. 
\end{proof}

%% file: Example.tex
\section{Concluding remarks and examples}

Theorem~\ref{thm:main-theorem} recovers the general-line case of the second Chern class criterion of Elencwajg and Forster {\cite[Corollary~2.12]{EF80}}:

\begin{corollary}
Let $\mathcal{E}$ be a vector bundle on $\mathbb{P}^n$, where $n\geq2$, and let $(a_1,\ldots,a_r)$ be the general splitting type of $\mathcal{E}$. Put $\mathcal{F} = \bigoplus_{i=1}^{r}\mathcal{O}_{\mathbb{P}^n}(a_i)$. Then
\begin{enumerate}
    \item[$(1)$] $c_2(\mathcal{E})\geq c_2(\mathcal{F})$ in $\mathrm{CH}^2(\mathbb{P}^n)\cong\mathbb{Z}$.
    \item[$(2)$] $\mathcal{E}\cong\mathcal{F}$ if and only if $c_2(\mathcal{E})= c_2(\mathcal{F})$.
\end{enumerate}
\end{corollary}

\begin{proof}
There exists an open subset $U$ of $\operatorname{Gr}(1,\mathbb{P}^n)$, such that $\mathcal{E}|_\ell \cong \bigoplus_{i=1}^r\mathcal{O}_{\mathbb{P}^1}(a_i)$ for all $\ell \in U$. Let $C_1,\ldots,C_N$ be the invariant curves of $\mathbb{P}^n$. Consider
\begin{align*}
    V_j = \{ g\in \operatorname{PGL}_{n+1} \mid gC_j \in U \}.
\end{align*}
The action of $\operatorname{PGL}_{n+1}$ on $\operatorname{Gr}(1,\mathbb{P}^n)$ is transitive, so each $V_j$ is a nonempty open subset of $\operatorname{PGL}_{n+1}$. Since $\operatorname{PGL}_{n+1}$ is irreducible, we may take $g\in\bigcap_{j=1}^N V_j$. Then $g$ maps all invariant curves into $U$. We have
\begin{align*}
    (g^*\mathcal{E})|_{C_j} \cong g^*(\mathcal{E}|_{gC_j}) \cong g^* \left( \bigoplus_{i=1}^r \mathcal{O}_{\mathbb{P}^1}(a_i) \right)  \cong \bigoplus_{i=1}^r \mathcal{O}_{\mathbb{P}^1}(a_i) , \quad j=1,\ldots,N,
\end{align*}
so that $g^*\mathcal{E}$ is uniform of type $(\mathcal{O}_{\mathbb{P}^n}(a_1),\ldots,\mathcal{O}_{\mathbb{P}^n}(a_r))$ with nef ordering in the sense of Definition~\ref{def:uniformity-toric}. By Theorem~\ref{thm:main-theorem}, we have $c_2(g^*\mathcal{E})\geq c_2(\mathcal{F})$ with equality if and only if $g^*\mathcal{E}\cong \mathcal{F}$. 

Let $h=c_1(\mathcal{O}_{\mathbb{P}^n}(1))$ be the hyperplane class. Since $g^*h=h$ and $\mathrm{CH}^2(\mathbb{P}^n)\cong\mathbb{Z}\cdot h^2$, we have $c_2(\mathcal{E})=g^*c_2(\mathcal{E})=c_2(g^*\mathcal{E})\geq c_2(\mathcal{F})$. This proves (1). Since $\mathcal{F}=\bigoplus_{i=1}^r \mathcal{O}_{\mathbb{P}^n}(a_i)$ is a homogeneous bundle, we have $g^*\mathcal{F}\cong\mathcal{F}$ and $(g^{-1})^*\mathcal{F}\cong\mathcal{F}$, so that $g^*\mathcal{E}\cong \mathcal{F}$ if and only if $\mathcal{E}\cong \mathcal{F}$. Now (2) is proved.
\end{proof}

We can extend Theorem~\ref{thm:main-theorem} to normal complete toric varieties, with the second Chern class equality interpreted in operational Chow cohomology $A^2(X)$.

\begin{corollary}\label{thm:main-theorem-normal-complete}
Let $X$ be a normal complete toric variety over an algebraically closed field of arbitrary characteristic. Let $\mathcal{E}$ be a vector bundle that is uniform of type $(\mathcal{L}_1,\ldots,\mathcal{L}_r)$ with nef ordering, and put $\mathcal F=\bigoplus_{i=1}^r L_i$. Then
\begin{enumerate}
  \item[$(1)$] $(c_2(\mathcal{E})-c_2(\mathcal{F})) \cap [X] \geq0$ in $\mathrm{CH}^2(X)$.
  \item[$(2)$] $\mathcal{E}\cong\mathcal{F}$ if and only if $c_2(\mathcal{E})=c_2(\mathcal{F})$ in $A^2(X)$.
\end{enumerate}
\end{corollary}

\begin{proof}
The toric Chow lemma and toric resolution give a smooth projective toric refinement $\pi:X'\rightarrow X$ that is proper and birational \cite[Theorems~6.1.18 and~11.1.9]{CLS11}. Every invariant curve $C'\subset X'$ is either contracted by $\pi$ or maps isomorphically onto an invariant curve $C\subset X$. In the first case, both $\pi^*\mathcal E|_{C'}$ and $\pi^*\mathcal F|_{C'}$ are trivial. In the second case, we have $(\pi^*\mathcal{E})|_{C'} \cong \pi^*(\mathcal E|_C) \cong \pi^*(\mathcal{F}|_C) \cong (\pi^*\mathcal{F})|_{C'}$. Therefore $\pi^*\mathcal E$ is uniform of type $(\pi^*\mathcal{L}_1,\ldots,\pi^*\mathcal{L}_r)$ in both cases. Since pullback preserves nefness, the ordering is nef.

Put $\alpha=c_2(\mathcal{E})-c_2(\mathcal{F})\in A^2(X)$. Compatibility of Chern classes with pullback gives
\begin{align*}
    \pi^*\alpha =c_2(\pi^*\mathcal{E})-c_2(\pi^*\mathcal{F}) \in A^2(X')=\mathrm{CH}^2(X').
\end{align*}

(1) By Theorem~\ref{thm:main-theorem}, we have $(\pi^*\alpha)\cap[X']\geq0$. The projection formula \cite[Theorem~3.2(c)]{Ful13} and the equality $\pi_*[X']=[X]$ give
\begin{align*}
    \pi_*((\pi^*\alpha)\cap[X']) =\alpha\cap\pi_*[X'] =\alpha\cap[X].
\end{align*}
Proper pushforward preserves effectivity \cite[\S~1.4]{Ful13}, so $\alpha\cap[X]\geq0$.

(2) It suffices to prove the if part. Suppose $\alpha=0$ in $A^2(X)$. Then $\pi^*\alpha=0$ and Theorem~\ref{thm:main-theorem} gives $\pi^*\mathcal{E}\cong\pi^*\mathcal{F}$. Since $X$ is normal and $\pi$ is proper and birational, we have $\pi_*\mathcal O_{X'}\cong\mathcal O_X$. The projection formula gives $\mathcal{E}\cong\mathcal{F}$. 
\end{proof}

We conclude this section with two examples. Example~\ref{ex-1} shows that uniformity with nef ordering does not imply splitting. Example~\ref{ex-2} shows that, without nef ordering, equality of second Chern classes need not imply splitting, even for a semistable bundle.

\begin{example}\label{ex-1}
Let $\pi:X\rightarrow \mathbb{P}^2$ be the blow-up of $\mathbb{P}^2$ at its three torus-fixed points and put $A=-K_X$. Then $T_X$ is a vector bundle that is uniform of type $(\mathcal{O}_X(2A),\mathcal{O}_X(-A))$ with nef ordering, but $T_X$ is not split. Moreover, we have 
\begin{align*}
    c_2(T_X)=6>-12=c_2(\mathcal{F}), \quad \mathcal{F}=\mathcal{O}_X(2A)\oplus\mathcal{O}_X(-A).
\end{align*}
This example was computed over $\mathbb C$ in \cite[Example~4.2(c), Table~4-1]{LY00}. We include a direct proof valid in arbitrary characteristic.
\end{example}

\begin{proof}[Proof of Example~\ref{ex-1}]
Write $D_1,D_2,D_3$ for the exceptional curves and $C_{12},C_{23},C_{13}$ for the strict transforms of the coordinate lines. The invariant curves on $X$ are precisely $D_1$, $D_2$, $D_3$, $C_{12}$, $C_{23}$ and $C_{13}$. These are illustrated in Figure~\ref{figure:the blow-up and the corresponding lattice fan map}. Write $H$ for the pullback of the class of a line on $\mathbb{P}^2$. Then
\begin{align*}
    A=-K_X=3H-D_1-D_2-D_3, \quad A^2=6.
\end{align*}

\begin{figure}[htbp]
  \centering
  \begin{tikzpicture}[
    x=0.95cm,y=0.95cm,
    curve/.style={line width=0.85pt,line cap=round},
    ray/.style={line width=0.85pt,line cap=round},
    map/.style={-{Latex[length=2.2mm]},line width=0.85pt},
    every node/.style={font=\small}
  ]
    % Upper left: the invariant curves of X.
    \begin{scope}
      \coordinate (A) at (-0.7,1.212);
      \coordinate (B) at ( 0.7,1.212);
      \coordinate (C) at ( 1.4,0);
      \coordinate (D) at ( 0.7,-1.212);
      \coordinate (E) at (-0.7,-1.212);
      \coordinate (F) at (-1.4,0);
      \foreach \P/\Q in {A/B,B/C,C/D,D/E,E/F,F/A}
        \draw[curve] ($(\P)!-0.25!(\Q)$)--($(\P)!1.25!(\Q)$);

      \node at (0,0.96) {$C_{12}$};
      \node at (-1.52,0.65) {$D_1$};
      \node at ( 1.52,0.65) {$D_2$};
      \node at (-0.76,-0.48) {$C_{13}$};
      \node at ( 0.76,-0.48) {$C_{23}$};
      \node at (0,-1.50) {$D_3$};
      \node[font=\large,anchor=east] at (-2.1,0) {$X$};
    \end{scope}

    % Upper right: the fan of X, with straight-edged shaded cones.
    \begin{scope}[shift={(5.7,0)}]
      \foreach \a/\b/\graylevel in
        {0/45/12,45/90/24,90/180/12,
         180/225/24,225/270/12,270/360/24} {
        \fill[black!\graylevel]
          (0,0)--(\a:1.25)--(\b:1.25)--cycle;
      }
      \draw[ray] (-1.55,0)--(1.65,0);
      \draw[ray] (0,-1.55)--(0,1.55);
      \draw[ray] (-1.30,-1.30)--(1.30,1.30);
      \node[font=\large,anchor=west] at (2.05,0) {$\Sigma_X$};
    \end{scope}

    % The vertical maps, centered beneath the upper diagrams.
    \draw[map] (0,-2.75)--(0,-4.10)
      node[midway,right=5pt] {$\pi$};
    \draw[map] (5.7,-2.75)--(5.7,-4.10);

    % Lower left: the invariant lines of P^2 and the fixed points.
    \begin{scope}[shift={(0,-6)}]
      \coordinate (P1) at (-1.05,0.80);
      \coordinate (P2) at ( 1.05,0.80);
      \coordinate (P3) at (0,-0.65);
      \draw[curve] ($(P1)!-0.18!(P2)$)--($(P1)!1.18!(P2)$);
      \foreach \P/\Q in {P1/P3,P2/P3}
        \draw[curve] ($(\P)!-0.12!(\Q)$)--($(\P)!1.45!(\Q)$);
      \foreach \P in {P1,P2,P3}
        \fill (\P) circle (1.8pt);
      \node[above=5pt] at (P1) {$p_1$};
      \node[above=5pt] at (P2) {$p_2$};
      \node[left=5pt] at (P3) {$p_3$};
      \node[font=\large,anchor=east] at (-2.1,0) {$\mathbb P^2$};
    \end{scope}

    % Lower right: the fan of P^2.
    \begin{scope}[shift={(5.7,-6)}]
      \foreach \a/\b/\graylevel in
        {0/90/12,90/225/24,225/360/32} {
        \fill[black!\graylevel]
          (0,0)--(\a:1.25)--(\b:1.25)--cycle;
      }
      \draw[ray] (0,0)--(1.65,0);
      \draw[ray] (0,0)--(0,1.55);
      \draw[ray] (0,0)--(-1.30,-1.30);
      \node[font=\large,anchor=west] at (2.05,0)
        {$\Sigma_{\mathbb P^2}$};
    \end{scope}
  \end{tikzpicture}
  \caption{The blow-up $\pi:X\rightarrow\mathbb{P}^2$ and the corresponding lattice fan map.}
  \label{figure:the blow-up and the corresponding lattice fan map}
\end{figure}
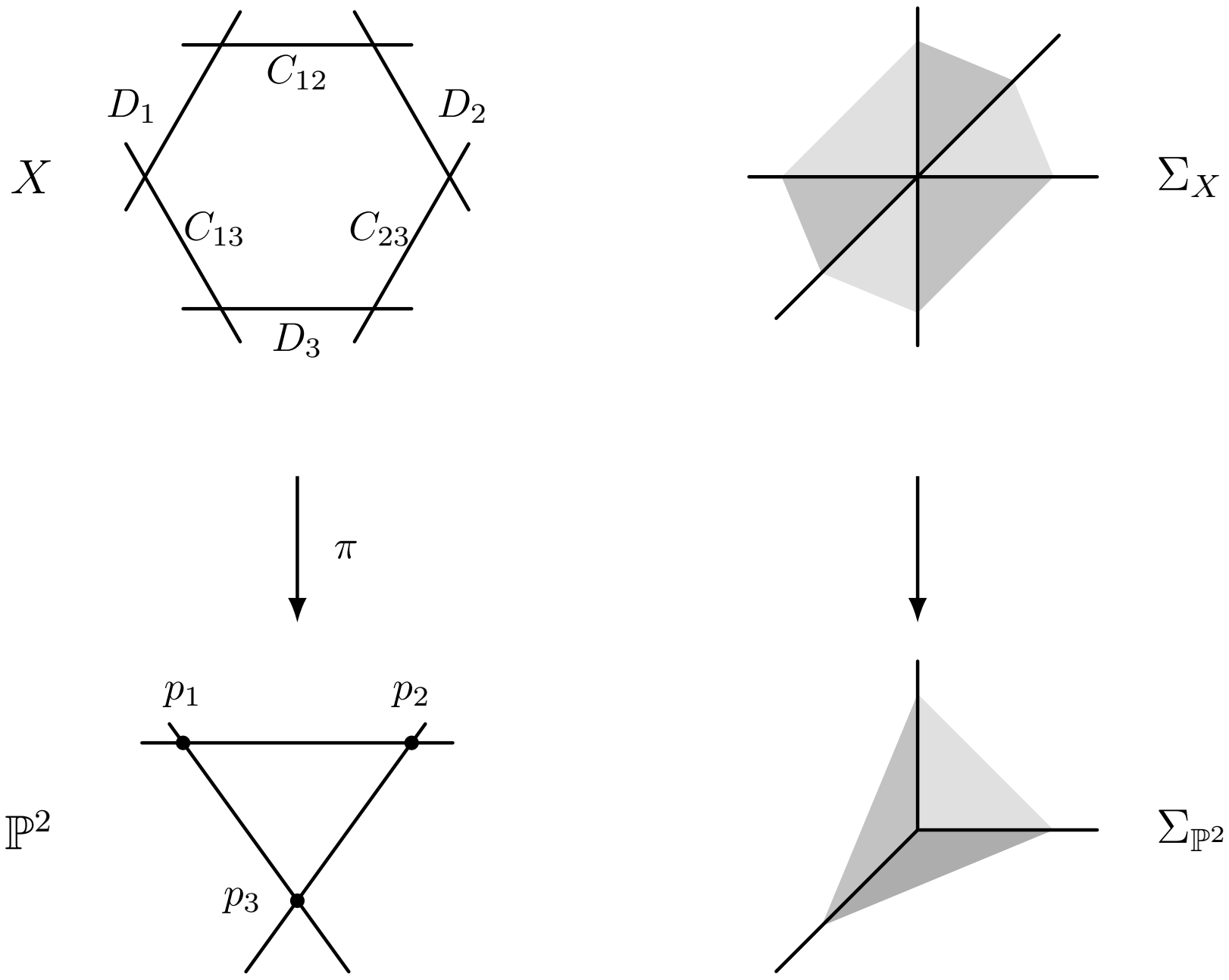

Every invariant curve $C$ on $X$ satisfies $C\cong\mathbb{P}^1$, $C^2=-1$ and $A\cdot C=1$. $A$ is ample by the toric Kleiman criterion \cite[Theorem~6.3.13]{CLS11}, thus $(\mathcal{O}_X(2A),\mathcal{O}_X(-A))$ is in nef ordering. The normal sequence of $C$ is
\begin{align*}
    0\longrightarrow \mathcal{O}_C(2) \longrightarrow T_X|_C \longrightarrow \mathcal{O}_C(-1) \longrightarrow0.
\end{align*}
Since $\operatorname{Ext}^1(\mathcal{O}_C(-1),\mathcal{O}_C(2))\cong H^1(C,\mathcal O_C(3))=0$, we have
\begin{align*}
    T_X|_C \cong \mathcal{O}_C(2) \oplus \mathcal{O}_C(-1) \cong \mathcal{O}_X(2A)|_C \oplus \mathcal{O}_X(-A)|_C.
\end{align*}
Therefore $T_X$ is uniform of type $(\mathcal{O}_X(2A),\mathcal{O}_X(-A))$ with nef ordering.

We show that $T_X$ does not split. Assume that $T_X \cong \mathcal{O}_X(D) \oplus \mathcal{O}_X(D')$. For every invariant curve $C$, we have $D\cdot C=2$ or $-1$, thus $D\cdot C\equiv2\pmod3$. Let $C_{12}$ be the strict transform of the coordinate line
that passes through $p_1$ and $p_2$. Since $H\sim D_1+D_2+C_{12}$, we have $ D\cdot H\equiv 6\equiv0\pmod3$. On the other hand, the strict transform $\Gamma$ of a line $\ell$ avoiding the three blown-up points satisfies
\begin{align*}
    T_X|_\Gamma \cong T_{\mathbb{P}^2}|_{\ell} \cong\mathcal{O}_\Gamma(2) \oplus \mathcal{O}_\Gamma(1).
\end{align*}
Since $H\sim\Gamma$, we have $D\cdot H=D\cdot\Gamma\in\{2,1\}$, a contradiction. Therefore $T_X$ is not split.

We now compare the second Chern classes of $T_X$ and its splitting model $\mathcal{F}=\mathcal{O}_X(2A)\oplus\mathcal{O}_X(-A)$. The general formula $c_i(T_{X_\Sigma}) = \sum_{\sigma\in\Sigma(i)} [V(\sigma)]$ gives
\begin{align*}
    c_2(T_X)=\sum_{\sigma\in\Sigma(2)} [V(\sigma)]=6[\mathrm{pt}]=6.
\end{align*}
But the second Chern class of the splitting model is
\begin{align*}
    c_2(\mathcal{F}) = c_2(\mathcal{O}_X(2A)\oplus\mathcal{O}_X(-A)) = -2A^2= -12 < c_2(T_X).
\end{align*}
Thus the second Chern class inequality in Theorem~\ref{thm:main-theorem} is strict in this example.
\end{proof}
 
\begin{example}\label{ex-2}
Let $X=\mathbb{F}_e$ ($e\geq1$) be the Hirzebruch surface. Let $C_0$ be its negative section and $F$ be the class of the fiber. Fix an ample divisor $H=C_0+(e+1)F$ on $X$. Put
\begin{align*}
    \mathcal{L}_1=\mathcal{O}_X((2e+2)F),\qquad \mathcal{L}_2=\mathcal{O}_X(2C_0+2eF),
\end{align*}
and $\mathcal{F}=\mathcal{L}_1\oplus\mathcal{L}_2$. Then there exists an $H$-semistable bundle $\mathcal{E}$ that is uniform of type $(\mathcal{L}_1,\mathcal{L}_2)$ and satisfies $c_2(\mathcal{E})=c_2(\mathcal{F})$, but neither $\mathcal{L}_1 \otimes \mathcal{L}_2^{-1}$ nor $\mathcal{L}_2 \otimes \mathcal{L}_1^{-1}$ is nef. $\mathcal{E}$ is not split and the corresponding numerical comparison in Proposition \ref{prop:numerical-comparison} is strictly negative.
\end{example}

\begin{proof}[Proof of Example~\ref{ex-2}]
Let $C_\infty\sim C_0+eF$ be the invariant section disjoint from $C_0$. Choose the canonical sections $x\in H^0(X,\mathcal{O}_X(C_0))$ and $y\in H^0(X,\mathcal{O}_X(C_\infty))$, so that $\operatorname{div}(x)=C_0$ and $\operatorname{div}(y)=C_\infty$. Let $\pi:X\to\mathbb P^1$ be the natural projection. Choose homogeneous coordinates $[u:v]$ so that the torus-fixed points are $0=[0:1]$ and $\infty=[1:0]$, and set
\begin{align*}
    \tau=\pi^*(uv^{e+1}) \in H^0(X,\mathcal O_X((e+2)F)) =H^0(X,\mathcal L_1\otimes\mathcal O_X(-eF)).
\end{align*}
Then $\operatorname{div}(\tau)=F_0+(e+1)F_\infty$.

\begin{figure}[htbp]
  \centering
  \begin{tikzpicture}[
    x=0.95cm,y=0.95cm,
    curve/.style={line width=0.85pt,line cap=round},
    ray/.style={line width=0.85pt,line cap=round},
    general fiber/.style={curve,densely dashed},
    map/.style={-{Latex[length=2.2mm]},line width=0.85pt},
    every node/.style={font=\small}
  ]
    % Upper left: the sections and fibers of the ruling.
    % C_0^2=-e, C_infinity^2=e, and each fiber has square zero.
    \draw[curve] (-1.80, 1.05)--(1.80, 1.05);
    \draw[curve] (-1.80,-1.05)--(1.80,-1.05);
    \draw[curve] (-1.40,-1.40)--(-1.40,1.40);
    \draw[curve] ( 1.40,-1.40)--( 1.40,1.40);
    \draw[general fiber] (0.35,-1.25)--(0.35,1.25);

    \node at (-0.40, 0.78) {$C_\infty$};
    \node at (-0.40,-0.78) {$C_0$};
    \node[anchor=east] at (-1.57,0.35) {$F_0$};
    \node[anchor=west] at ( 1.57,0.35) {$F_\infty$};
    \node[anchor=west] at (0.52,0) {$F_t$};
    \node[font=\large,anchor=east] at (-2.50,0)
      {$\mathbb F_e$};

    % Upper right: rays (1,0), (0,1), (-1,2), and (0,-1).
    % The divisor of (0,1) is C_0; that of (0,-1) is C_infinity.
    % The other two ray divisors are F_0 and F_infinity.
    \begin{scope}[shift={(5.7,0)}]
      \coordinate (shadeR) at ( 1.25,0);
      \coordinate (shadeU) at (0, 1.25);
      \coordinate (shadeL) at
        ({-1.25/sqrt(5)},{2.50/sqrt(5)});
      \coordinate (shadeD) at (0,-1.25);
      \foreach \P/\Q/\graylevel in
        {shadeR/shadeU/12,shadeU/shadeL/24,
         shadeL/shadeD/12,shadeD/shadeR/24} {
        \fill[black!\graylevel] (0,0)--(\P)--(\Q)--cycle;
      }
      \draw[ray] (0,0)--(1.65,0);
      \draw[ray] (0,-1.55)--(0,1.55);
      \draw[ray] (0,0)--
        ({-1.70/sqrt(5)},{3.40/sqrt(5)});
      \node[font=\large,anchor=west] at (2.05,0)
        {$\Sigma_{\mathbb F_e}$};
    \end{scope}

    % The ruling and the corresponding map of fans.
    \draw[map] (0,-2.05)--(0,-3.35)
      node[midway,right=5pt] {$\pi$};
    \draw[map] (5.7,-2.05)--(5.7,-3.35)
      node[midway,right=5pt] {$(a,b)\mapsto a$};

    % Lower left: the base P^1, with the images of the three fibers.
    \begin{scope}[shift={(0,-4.35)}]
      \draw[curve] (-1.80,0)--(1.80,0);
      \fill (-1.40,0) circle (1.8pt);
      \fill ( 0.35,0) circle (1.8pt);
      \fill ( 1.40,0) circle (1.8pt);
      \node[below=5pt] at (-1.40,0) {$0$};
      \node[below=5pt] at ( 0.35,0) {$t$};
      \node[below=5pt] at ( 1.40,0) {$\infty$};
      \node[font=\large,anchor=east] at (-2.50,0)
        {$\mathbb P^1$};
    \end{scope}

    % Lower right: the two one-dimensional cones of the fan of P^1.
    \begin{scope}[shift={(5.7,-4.35)}]
      \draw[ray] (-1.55,0)--(1.65,0);
      \fill (0,0) circle (1.5pt);
      \node[font=\large,anchor=west] at (2.05,0)
        {$\Sigma_{\mathbb P^1}$};
    \end{scope}
  \end{tikzpicture}
  \caption{The Hirzebruch surface and the corresponding fans.}
  \label{figure:the Hirzebruch surface and the corresponding fans}
\end{figure}
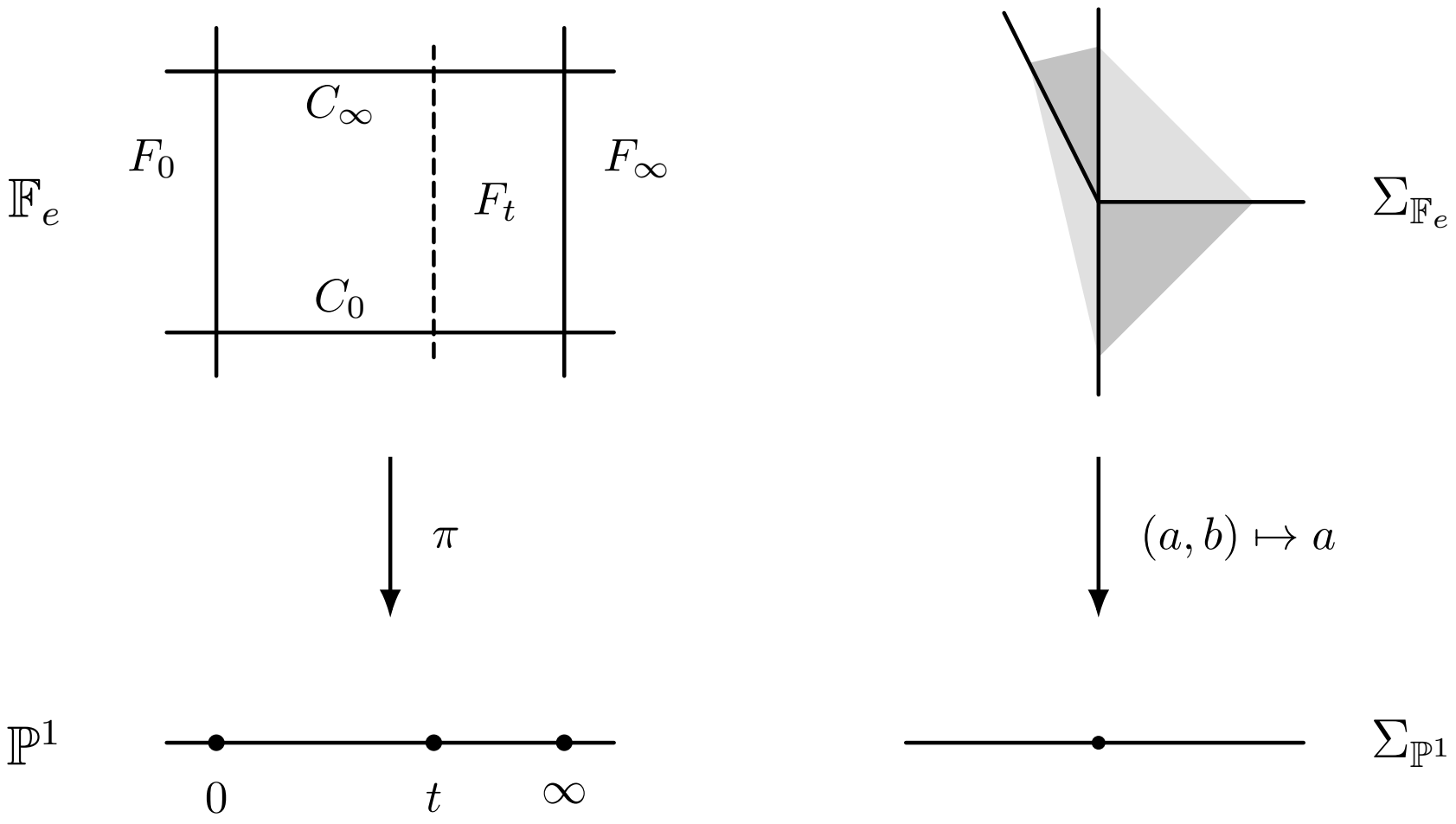

Define $\mathcal{E}$ by the exact sequence: 
\begin{equation}
    0 \longrightarrow \mathcal{O}_X(eF) \xrightarrow{\, (\tau,x,y)\,} \mathcal{L}_1 \oplus \mathcal{O}_X(C_0+eF) \oplus \mathcal{O}_X(C_0+2eF) \longrightarrow\mathcal{E}\longrightarrow0. \label{eq:definition-of-E-in-example}
\end{equation}
Since $C_0\cap C_\infty=\varnothing$, the sections $x$ and $y$
have no common zero. Hence $(\tau,x,y)$ is a subbundle
inclusion, and its cokernel $\mathcal{E}$ is locally free.

The invariant curves on $X$ are the two sections $C_0$, $C_\infty$ and the two fibers $F_0,F_\infty$. See Figure~\ref{figure:the Hirzebruch surface and the corresponding fans}. On $C_0$, the section $x$ vanishes and $y$ is nowhere zero, hence by (\ref{eq:definition-of-E-in-example}) we have
\begin{align*}
    \mathcal{E}|_{C_0} &\cong \mathcal{O}_X(C_0+eF)|_{C_0} \oplus \operatorname{Coker} \left( \mathcal{O}_X(eF)|_{C_0} \xrightarrow{\, (\tau,y)\,} \mathcal{L}_1|_{C_0} \oplus \mathcal{O}_X(C_0+2eF)|_{C_0} \right) \\
    &\cong \mathcal{O}_{\mathbb{P}^1} \oplus \operatorname{Coker} \left( \mathcal{O}_{\mathbb{P}^1}(e) \xrightarrow{\, (\tau,y)\,} \mathcal{O}_{\mathbb{P}^1}(2e+2) \oplus \mathcal{O}_{\mathbb{P}^1}(e) \right) \\
    &\cong \mathcal{O}_{\mathbb{P}^1} \oplus \mathcal{O}_{\mathbb{P}^1}(2e+2) \cong \mathcal{F}|_{C_0}.
\end{align*}
In the same fashion one can prove:
\begin{align*}
    \mathcal{E}|_{C_{\infty}} &\cong \mathcal{O}_{\mathbb{P}^1}(2e) \oplus \mathcal{O}_{\mathbb{P}^1}(2e+2) \cong \mathcal{F}|_{C_{\infty}} \\
    \mathcal{E}|_{F_{0}} &\cong \mathcal{O}_{\mathbb{P}^1} \oplus \mathcal{O}_{\mathbb{P}^1}(2) \cong \mathcal{F}|_{F_0} \\
    \mathcal{E}|_{F_{\infty}} &\cong \mathcal{O}_{\mathbb{P}^1} \oplus \mathcal{O}_{\mathbb{P}^1}(2) \cong \mathcal{F}|_{F_{\infty}}.
\end{align*}
Therefore $\mathcal{E}$ is uniform of type $(\mathcal{L}_1,\mathcal{L}_2)$. On any fiber $F_t$ with $t \neq 0, \infty$, the component defined by $\tau$ restricts to an isomorphism. The same method gives $\mathcal{E}|_{F_t} \cong \mathcal{O}_{\mathbb{P}^1}(1)^{\oplus2}$, which is different from $\mathcal{E}|_{F_0}$ and $\mathcal{E}|_{F_{\infty}}$. Hence $\mathcal E$ is not split.

The cokernel of $(x,y):\mathcal{O}_X(eF) \rightarrow \mathcal{O}_X(C_0+eF) \oplus \mathcal{O}_X(C_0+2eF)$ is $\mathcal{L}_2$. Hence we have an exact sequence: $0\rightarrow\mathcal{L}_1 \rightarrow \mathcal{E} \rightarrow\mathcal{L}_2 \rightarrow 0$. Therefore $c_2(\mathcal{E})=c_1(\mathcal{L}_1)c_1(\mathcal{L}_2)=c_2(\mathcal{F})$. Both $\mathcal{L}_1$ and $\mathcal{L}_2$ have $H$-slope $2e+2$, so their extension $\mathcal E$ is $H$-semistable. The $H$-slope H-N filtration of $\mathcal{E}$ therefore is just: $0 = \mathcal{E}_0 \subset \mathcal{E}_1=\mathcal{E}$. We have
\begin{align*}
    a_1 = c_1(\mathcal{L}_1) = (2e+2)F, \quad a_2 = c_1(\mathcal{L}_2) = 2C_0+2eF, \quad b_1=b_2=\frac{a_1+a_2}{2}.
\end{align*}
Neither ordering is nef because
\begin{align*}
    (a_1-a_2)\cdot F=-2<0,\qquad (a_2-a_1)\cdot C_0=-2e-2<0.
\end{align*}
The numerical comparison in Proposition \ref{prop:numerical-comparison} is 
\begin{align*}
    Q=\sum_{i=1}^2(a_i^2-b_i^2) = \frac12(a_1-a_2)^2 = \frac{1}{2} (-2C_0+2F)^2 = -2e-4<0.
\end{align*}
\end{proof}

%% file: bibliography.bib
@article{Sat76,
  author  = {Sato, Ei-ichi},
  title   = {Uniform vector bundles on a projective space},
  journal = {Journal of the Mathematical Society of Japan},
  volume  = {28},
  number  = {1},
  year    = {1976},
  pages   = {123--132},
  doi     = {10.2969/jmsj/02810123}
}

@article{EF80,
  author  = {Elencwajg, Georges and Forster, Otto},
  title   = {Bounding cohomology groups of vector bundles on
             {$\mathbb{P}^n$}},
  journal = {Mathematische Annalen},
  volume  = {246},
  number  = {3},
  year    = {1980},
  pages   = {251--270},
  doi     = {10.1007/BF01371047}
}

@article{BR10,
  author  = {Bertone, Cristina and Roggero, Margherita},
  title   = {Splitting type, global sections and {Chern} classes
             for torsion free sheaves on {$\mathbb{P}^N$}},
  journal = {J. Korean Math. Soc.},
  volume  = {47},
  number  = {6},
  year    = {2010},
  pages   = {1147--1165},
  doi     = {10.4134/JKMS.2010.47.6.1147}
}

@article{MOS12,
  author  = {Mu{\~n}oz, Roberto and Occhetta, Gianluca
             and Sol{\'a} Conde, Luis E.},
  title   = {Uniform vector bundles on {Fano} manifolds
             and applications},
  journal = {J. Reine Angew. Math.},
  volume  = {664},
  year    = {2012},
  pages   = {141--162},
  doi     = {10.1515/CRELLE.2011.103}
}

@article{Pan15,
  author  = {Pan, Xuanyu},
  title   = {Triviality and split of vector bundles
             on rationally connected varieties},
  journal = {Math. Res. Lett.},
  volume  = {22},
  number  = {2},
  year    = {2015},
  pages   = {529--547},
  doi     = {10.4310/MRL.2015.v22.n2.a10}
}

@article{DFG21,
  author  = {Du, Rong and Fang, Xinyi and Gao, Yun},
  title   = {Vector bundles on rational homogeneous spaces},
  journal = {Ann. Mat. Pura Appl. (4)},
  volume  = {200},
  number  = {6},
  year    = {2021},
  pages   = {2797--2827},
  doi     = {10.1007/s10231-021-01103-8}
}

@article{FLL25,
  author  = {Fang, Xinyi and Li, Duo and Li, Yanjie},
  title   = {Uniform bundles on generalized {Grassmannians}},
  journal = {Int. Math. Res. Not. IMRN},
  volume  = {2025},
  number  = {5},
  year    = {2025},
  pages   = {rnaf042},
  doi     = {10.1093/imrn/rnaf042}
}

@article{GRT16,
  author        = {Greb, Daniel and Ross, Julius and Toma, Matei},
  title         = {Variation of {Gieseker} moduli spaces via quiver {GIT}},
  journal       = {Geometry \& Topology},
  year          = {2016},
  volume        = {20},
  number        = {3},
  pages         = {1539--1610},
  doi           = {10.2140/gt.2016.20.1539},
  eprint        = {1409.7564},
  archivePrefix = {arXiv},
  primaryClass  = {math.AG},
  url           = {https://arxiv.org/abs/1409.7564}
}

@article{Lan22,
  author        = {Langer, Adrian},
  title         = {On boundedness of semistable sheaves},
  journal       = {Documenta Mathematica},
  year          = {2022},
  volume        = {27},
  pages         = {1--16},
  doi           = {10.4171/DM/865},
  eprint        = {2107.03125},
  archivePrefix = {arXiv},
  primaryClass  = {math.AG},
  url           = {https://arxiv.org/abs/2107.03125}
}

@misc{Lan23err,
  author       = {Langer, Adrian},
  title        = {Erratum to ``{On} boundedness of semistable sheaves''},
  year         = {2023},
  month        = mar,
  howpublished = {\url{https://www.mimuw.edu.pl/~alan/postscript/Boundedness-erratum.pdf}}
}

@article{FL22,
  author        = {Fulger, Mihai and Langer, Adrian},
  title         = {Positivity vs. slope semistability for bundles with vanishing discriminant},
  journal       = {Journal of Algebra},
  year          = {2022},
  volume        = {609},
  pages         = {657--687},
  doi           = {10.1016/j.jalgebra.2022.07.014},
  eprint        = {2112.14929},
  archivePrefix = {arXiv},
  primaryClass  = {math.AG},
  url           = {https://arxiv.org/abs/2112.14929}
}

@book{HL10, place={Cambridge}, edition={2nd}, series={Cambridge Mathematical Library}, title={The Geometry of Moduli Spaces of Sheaves}, publisher={Cambridge University Press}, author={Huybrechts, Daniel and Lehn, Manfred}, year={2010}, collection={Cambridge Mathematical Library}}

@incollection{Sun2010,
  author    = {Sun, Xiaotao},
  title     = {{Frobenius} morphism and semi-stable bundles},
  booktitle = {Algebraic Geometry in East Asia---Seoul 2008},
  series    = {Advanced Studies in Pure Mathematics},
  volume    = {60},
  pages     = {161--182},
  publisher = {Mathematical Society of Japan},
  address   = {Tokyo},
  year      = {2010},
  doi       = {10.2969/aspm/06010161},
  eprint    = {0904.1560},
  archivePrefix = {arXiv},
  primaryClass  = {math.AG}
}

@book{Kol96,
  author    = {Koll{\'a}r, J{\'a}nos},
  title     = {Rational Curves on Algebraic Varieties},
  series    = {Ergebnisse der Mathematik und ihrer Grenzgebiete.
               3. Folge},
  volume    = {32},
  publisher = {Springer-Verlag},
  address   = {Berlin},
  year      = {1996},
  doi       = {10.1007/978-3-662-03276-3}
}

@article{BdS13,
  author  = {Biswas, Indranil and dos Santos, Jo{\~a}o Pedro},
  title   = {Triviality criteria for bundles over rationally connected varieties},
  journal = {Journal of the Ramanujan Mathematical Society},
  volume  = {28},
  number  = {4},
  year    = {2013},
  pages   = {423--442},
  url     = {https://www.mathjournals.org/jrms/2013-028-004/2013-028-004-003.html}
}

@article{Har66,
  author  = {Hartshorne, Robin},
  title   = {Ample vector bundles},
  journal = {Publications Math\'ematiques de l'IH\'ES},
  volume  = {29},
  year    = {1966},
  pages   = {63--94},
  doi     = {10.1007/BF02684806},
  url     = {https://www.numdam.org/item/PMIHES_1966__29__63_0/}
}

@book{Har77,
  author    = {Hartshorne, Robin},
  title     = {Algebraic Geometry},
  series    = {Graduate Texts in Mathematics},
  volume    = {52},
  publisher = {Springer-Verlag},
  address   = {New York},
  year      = {1977}
}

@article{Har80,
  author  = {Hartshorne, Robin},
  title   = {Stable reflexive sheaves},
  journal = {Mathematische Annalen},
  volume  = {254},
  year    = {1980},
  pages   = {121--176}
}

@misc{LY00,
  author        = {Liu, Chien-Hao and Yau, Shing-Tung},
  title         = {On the splitting type of an equivariant vector bundle
                   over a toric manifold},
  year          = {2000},
  eprint        = {math/0002031},
  archivePrefix = {arXiv},
  primaryClass  = {math.AG},
  note          = {arXiv:math/0002031},
  url           = {https://arxiv.org/abs/math/0002031}
}

@article{HMP10,
  author        = {Hering, Milena and Musta\c{t}\u{a}, Mircea and Payne, Sam},
  title         = {Positivity properties of toric vector bundles},
  journal       = {Annales de l'Institut Fourier},
  year          = {2010},
  volume        = {60},
  number        = {2},
  pages         = {607--640},
  doi           = {10.5802/aif.2534},
  url           = {https://www.numdam.org/articles/10.5802/aif.2534/}
}

@article{BS24,
  author  = {Brown, Michael K. and Sayrafi, Mahrud},
  title   = {A short resolution of the diagonal for smooth projective
             toric varieties of {Picard} rank 2},
  journal = {Algebra Number Theory},
  volume  = {18},
  number  = {10},
  year    = {2024},
  pages   = {1923--1943},
  doi     = {10.2140/ant.2024.18.1923}
}

@misc{Say24,
  author = {Sayrafi, Mahrud},
  title  = {Splitting of vector bundles on toric varieties},
  year   = {2024},
  note   = {Preprint, arXiv:2412.19793},
  url    = {https://arxiv.org/abs/2412.19793}
}

@book{CLS11,
  author    = {Cox, David A. and Little, John B. and Schenck, Henry K.},
  title     = {Toric Varieties},
  series    = {Graduate Studies in Mathematics},
  volume    = {124},
  publisher = {American Mathematical Society},
  address   = {Providence, RI},
  year      = {2011},
  isbn      = {978-0-8218-4819-7},
  doi       = {10.1090/gsm/124}
}

@book{Ful13,
  title={Intersection theory},
  author={Fulton, William},
  year={2013},
  publisher={Springer Science \& Business Media}
}

@article{FS97,
  author  = {Fulton, William and Sturmfels, Bernd},
  title   = {Intersection theory on toric varieties},
  journal = {Topology},
  volume  = {36},
  number  = {2},
  year    = {1997},
  pages   = {335--353},
  doi     = {10.1016/0040-9383(96)00016-X}
}

@article{FMSS95,
  author  = {Fulton, William and MacPherson, Robert and
             Sottile, Frank and Sturmfels, Bernd},
  title   = {Intersection theory on spherical varieties},
  journal = {Journal of Algebraic Geometry},
  volume  = {4},
  number  = {1},
  year    = {1995},
  pages   = {181--193}
}

@incollection{Huh18,
  author    = {Huh, June},
  title     = {Tropical geometry of matroids},
  booktitle = {Current Developments in Mathematics 2016},
  publisher = {International Press},
  year      = {2018},
  pages     = {1--46},
  url       = {https://web.math.princeton.edu/~huh/TropicalMatroids.pdf}
}
